\documentclass[11pt,reqno]{amsart}
\usepackage[a4paper, left=20mm, right=20mm, top=20mm, bottom=20mm]{geometry}
\usepackage{graphicx}
\usepackage{amsmath,amsfonts,amssymb,amsthm,amscd}
\usepackage{cite}
\usepackage{latexsym}
\usepackage{mathrsfs}
\usepackage{braket}
\usepackage{url}
\usepackage{xcolor}

\makeatletter
\@namedef{subjclassname@2020}{%
  \textup{2020} Mathematics Subject Classification}
\makeatother

\usepackage[hidelinks]{hyperref}

\numberwithin{equation}{section}

\newtheorem{thm}{Theorem}[section]
\newtheorem{corr}[thm]{Corollary}
\newtheorem{lem}[thm]{Lemma}
\newtheorem{prop}[thm]{Proposition}

\theoremstyle{definition}

\theoremstyle{remark}
\newtheorem{rem}[thm]{Remark}

\renewenvironment{cases}{\left\{\begin{aligned}}{\end{aligned}\right.}	
\def\pt{\partial}

\newcommand{\ud}{\mathrm{d}}           
\newcommand{\ue}{\mathrm{e}}           
\newcommand{\R}{\mathbb{R}}            
\renewcommand{\S}{\mathbb{S}}

\newcommand{\mibb}[1]{\left[#1\right]}
\newcommand{\sibb}[1]{\left(#1\right)}
\renewcommand{\set}[1]{\left\{#1\right\}}
\newcommand{\norm}[1]{\left|#1\right|}
\newcommand{\Norm}[1]{\left\lVert#1\right\rVert}
\newcommand{\eval}[2]{\left.#1\right|_{#2}}
\newcommand{\inner}[2]{\left\langle #1,#2 \right\rangle}

\newcommand{\deriv}[2]{\frac{\ud #1}{\ud #2}}                    
\newcommand{\minus}{\backslash}
\newcommand{\intersect}{\cap}

\newcommand{\tensor}{\otimes}
\newcommand{\laplace}{\Delta}
\newcommand{\grad}{\nabla}

\newcommand{\qint}[3]{\int_{#1}#2\ud #3}
\renewcommand{\iint}[4]{\int_{#1}^{#2}#3\ud #4}
\newcommand{\Hess}{\mathrm{Hess}\,}
\renewcommand{\div}{\mathrm{div}}

\newcommand{\Ric}{\mathrm{Ric}}
\newcommand{\Sec}{\mathrm{Sec}}
\newcommand{\tr}{\mathrm{tr}}
\newcommand{\cut}[1]{c\sibb{#1}}
\DeclareMathOperator{\inj}{inj}
\newcommand{\qtext}[1]{\quad\text{#1}\quad}
\renewcommand{\Cap}{\mathrm{Cap}}

\newcommand{\calI}{\mathcal{I}}

\newcommand{\calT}{\mathcal{T}}

\newcommand{\scrC}{\mathscr{C}}
\newcommand{\scrL}{\mathscr{L}}

\renewcommand{\b}[1]{\overline{#1}}

\newcommand{\h}[1]{\widehat{#1}}

\begin{document}
	\title[Weighted $p$-Capacity Estimates]{Sharp $p$-Capacity Estimates on Weighted Manifolds}
	\author[C.~Pan]{Chen~Pan}
	\address{School of Mathematics, Sichuan University, Chengdu 610065, Sichuan,  P.~R.~China}
	\email{\href{mailto:2026322010031@stu.scu.edu.cn}{2026322010031@stu.scu.edu.cn}}
	\author[D.~Zhao]{Dongjie~Zhao}
	\address{School of Mathematics, Sichuan University, Chengdu 610065, Sichuan,  P.~R.~China}
	\email{\href{mailto:kridomss@gmail.com}{kridomss@gmail.com}}
	\date{\today}
	
	\begin{abstract}
		Let $B_\rho$ and $B_R$ be geodesic balls centered at $o$ on a weighted manifold $(M^n,g,\ue^h\ud\mu_g)$, where $0<\rho<R$. For any $p>1$, we obtain sharp upper and lower estimates for the weighted $p$-capacity $\Cap_{p,h}(B_\rho,B_R)$ under suitable assumptions on the radial curvatures and $\pt_r h$. Equality for some $0<\rho<R$ implies that $B_R$ is isometric to the corresponding ball in the rotationally symmetric model. The same comparison method also yields a Liouville-type theorem for weak $p$-supersolutions which need not be bounded from below.
		Without any curvature assumption, we further estimate the difference between the radial capacity and the weighted $p$-capacity. In the unweighted case with $p=2$ and $n\geq3$, this answers a question of Jauregui.
	\end{abstract}
	\maketitle

\section{Introduction}\label{sec-intro}
Let $(M^n,g)$ be a connected, complete and noncompact Riemannian manifold with $n\geq2$, and let $\ud\mu_h=\ue^h\ud\mu_g$ for some $h\in C^\infty(M)$. Fix $o\in M$ and denote by $B_r$ the geodesic ball of radius $r$ centered at $o$. In this paper, we study the weighted $p$-capacity
\[ \Cap_{p,h}(B_\rho,B_R)=\inf\set{\qint{B_R}{\norm{\grad u}^p}{\mu_h}:u\in W_0^{1,p}(B_R,\ud\mu_h),\ u=1\text{ a.e. in }B_\rho}, \]
where $p>1$ and $0<\rho<R$.

In Euclidean space, the Wiener criterion characterizes regular boundary points of the Dirichlet problem for the $p$-Laplacian in terms of relative $p$-capacity. See Wiener \cite{W24} for $p=2$ and Maz'ya \cite{M70} and Kilpel\"ainen and Mal\'y \cite{KM94} for general $p>1$. For a class of degenerate elliptic equations, Fabes, Jerison and Kenig \cite{FJK82} obtained a Wiener criterion in terms of weighted capacity.

In weighted $\R^n$, Bj\"orn, Bj\"orn and Lehrb\"ack \cite{BBL23} obtained upper and lower bounds for the $p$-capacity of $B_\rho$ relative to $B_R$ in terms of the weighted volumes of $B_t$, $\rho\leq t\leq R$. Their estimates hold for $2\rho\leq R$ whenever the weighted measure is doubling and supports a $p$-Poincar\'e inequality. See also \cite{HKM06,BBL17,BBC24} for related results.

On a rotationally symmetric manifold, the $p$-capacity of balls centered at the origin is determined by the areas of the concentric geodesic spheres. See Grigor'yan \cite{G99b} and Troyanov \cite{T99}. For $p=2$, Hurtado, Palmer and Rosales \cite{HPR20b,HPR20} obtained the corresponding formula on weighted models. Under suitable assumptions on the radial Ricci curvature and $\pt_r h$, they compared the capacity-to-area ratio of two concentric balls of finite radii with the corresponding ratio on a weighted model. By letting the outer radius tend to infinity, they obtained a sufficient condition for weighted parabolicity. Their argument in \cite{HPR20} motivates our upper estimate for general $p>1$.

For $p=2$, Hurtado, Palmer and Ritor\'e \cite{HPR12} obtained upper and lower estimates for the capacity of a compact set $K$ and showed that $M\minus\mathrm{int}(K)$ is isometric to a warped product in the equality cases. For $p>1$, Jin, L\"u and Yin \cite{JLY26} obtained sharp upper estimates for the relative $p$-capacity under a lower Ricci curvature bound. In the equality cases, the region between the two boundaries is isometric to a warped product.

Our first two theorems give sharp upper and lower estimates for both the weighted $p$-capacity $\Cap_{p,h}(B_\rho,B_R)$ and the capacity-to-area ratio $\Cap_{p,h}(B_\rho,B_R)/A_h(\rho)$. If equality holds in any of these estimates for some $0<\rho<R$, then the whole ball $B_R$ is isometric to the corresponding ball in the rotationally symmetric model.

To state our results, let $r=d_g(o,\cdot)$ and denote by $\inj(o)$ the injectivity radius at $o$. The function $A_h$ defined in Subsection~\ref{ssec-weighmfd} gives the weighted area of $\pt B_t$ for almost every $t>0$. For a positive function $\sigma$, write
\[ \calI_{\sigma,p}(\rho,R):=\iint{\rho}{R}{\sigma(t)^{-\frac1{p-1}}}{t},\qquad \scrC_{\sigma,p}(\rho,R):=\calI_{\sigma,p}(\rho,R)^{1-p}. \]
Let $0<R_0\leq\infty$, $w\in C^\infty([0,R_0))$ and $f\in C^1([0,R_0))$ satisfy
\[ w(0)=0,\qquad w'(0)=1,\qquad f(0)=0,\qquad w(t)>0\quad\forall t\in(0,R_0). \]
Denote by $B_t^w$ the ball of radius $t$ centered at the origin of the rotationally symmetric model with metric $g_w=\ud r^2+w(r)^2g_{\S^{n-1}}$ and weight $\ue^{f(r)}$. We do not assume that the metric or the weight extends smoothly across the origin. In the following two theorems, we take $\sigma=\norm{\S^{n-1}}w^{n-1}\ue^f$, so that $\scrC_{\sigma,p}(\rho,R)$ is the weighted $p$-capacity of $(B_\rho^w,B_R^w)$.

For the upper estimate, we consider the following three conditions in $\{0<r<R_0\}\minus\cut{o}$, and require $f\in C^2([0,R_0))$ in the last two. The Bakry--\'Emery Ricci tensors are defined in Subsection~\ref{ssec-weighmfd}.
\begin{equation*}\tag{C1}\label{eq-main-upper-curvature}
 \Ric(\grad r,\grad r)\geq-(n-1)\frac{w''}{w},\qquad \pt_r h\leq f'.
\end{equation*}
\begin{equation*}\tag{C2}\label{eq-main-infty-curvature}
 \Ric_h^\infty(\grad r,\grad r)\geq-(n-1)\frac{w''}{w}-f'',\qquad w'\pt_r h\leq f'w'.
\end{equation*}
\begin{equation*}\tag{C3}\label{eq-main-finite-model-curvature}
 \Ric_h^N(\grad r,\grad r)\geq-(n-1)\frac{w''}{w}-f''-\frac{(f')^2}{N},\qquad \pt_r h\leq f'\leq N\frac{w'}{w},\qquad N>0.
\end{equation*}

\begin{thm}\label{thm-mainUpper}
Suppose that \eqref{eq-main-upper-curvature}, \eqref{eq-main-infty-curvature} or \eqref{eq-main-finite-model-curvature} holds. Then, for each $p>1$ and any $0<\rho<R<R_0$,
\begin{equation}\label{eq-main-upper-capacity}
 \frac{\Cap_{p,h}(B_\rho,B_R)}{A_h(\rho)}\leq\frac{\scrC_{\sigma,p}(\rho,R)}{\sigma(\rho)},\qquad \Cap_{p,h}(B_\rho,B_R)\leq\ue^{h(o)}\scrC_{\sigma,p}(\rho,R).
\end{equation}
Equality holds in either inequality for some $0<\rho<R<R_0$ and some $p>1$ if and only if $(B_R,g)$ is isometric to $(B_R^w,g_w)$ and $\pt_r h=f'$ in $B_R\minus\b{B_\rho}$ for the first inequality or in $B_R\minus\{o\}$ for the second inequality.
\end{thm}

Under \eqref{eq-main-infty-curvature} or \eqref{eq-main-finite-model-curvature}, equality in the first inequality of \eqref{eq-main-upper-capacity} already implies $h=h(o)+f(r)$ in $B_R$.

For $h=f=0$, $w(t)=\sinh t$ and $\Ric\geq-(n-1)g$, the first inequality of \eqref{eq-main-upper-capacity} also follows from \cite{JLY26} if $R<\inj(o)$ and $\pt B_\rho$ has constant mean curvature $(n-1)\coth\rho$. Theorem~\ref{thm-mainUpper} requires no smoothness assumption on the two spheres.

Without any assumption on $\pt_r h$, we also obtain a strict inequality (see Corollary~\ref{corr-finiteN}). In fact, let $N>0$ and $\sigma_N=\norm{\S^{n-1}}w^{n+N-1}$. If $\Ric_h^N(\grad r,\grad r)\geq-(n+N-1)w''/w$ in $\{0<r<R_0\}\minus\cut{o}$, then for any $p>1$ and $0<\rho<R<R_0$ we have
\begin{equation}\label{eq-main-finite-capacity}
 \frac{\Cap_{p,h}(B_\rho,B_R)}{A_h(\rho)}<\frac{\scrC_{\sigma_N,p}(\rho,R)}{\sigma_N(\rho)}.
\end{equation}

For $p=2$, Hurtado, Palmer and Rosales \cite{HPR20} also obtained a lower estimate for concentric balls centered at a pole under an upper bound on the radial sectional curvatures and a lower bound on $\pt_r h$. We consider the corresponding problem for $p>1$ and radii less than $\inj(o)$.

\begin{thm}\label{thm-mainLower}
Suppose that $R_0\leq\inj(o)$ and that, for any $0<r<R_{0}$ and every two-dimensional plane $\Pi$ containing $\grad r$, we have
\[ \Sec(\Pi)\leq-\frac{w''(r)}{w(r)},\qquad\pt_r h\geq f'. \]
Then, for each $p>1$ and any $0<\rho<R<R_0$,
\begin{equation}\label{eq-main-lower-capacity}
    \frac{\Cap_{p,h}(B_\rho,B_R)}{A_h(\rho)}
    \geq\frac{\scrC_{\sigma,p}(\rho,R)}{\sigma(\rho)},\qquad
    \Cap_{p,h}(B_\rho,B_R)\geq\ue^{h(o)}\scrC_{\sigma,p}(\rho,R).
\end{equation}
Equality holds in either inequality for some $0<\rho<R<R_0$ and some $p>1$ if and only if $(B_R,g)$ is isometric to $(B_R^w,g_w)$ and $\pt_r h=f'$ in $B_R\minus\b{B_\rho}$ for the first inequality or in $B_R\minus\{o\}$ for the second inequality.
\end{thm}

By the Laplacian comparison theorem, the curvature assumptions ensure that $A_h/\sigma$ is non-increasing in Theorem~\ref{thm-mainUpper} and non-decreasing in Theorem~\ref{thm-mainLower}. We obtain the upper and lower estimates by comparing $\Cap_{p,h}(B_\rho,B_R)$ with the radial capacity $\scrC_{\sigma,p}(\rho,R)$ of the corresponding weighted model.

For the rigidity, suppose that one of the inequalities in \eqref{eq-main-upper-capacity} or \eqref{eq-main-lower-capacity} becomes an equality for some $0<\rho<R<R_0$. We first show that
\[ \laplace_h r=\frac{\sigma'}{\sigma}=(n-1)\frac{w'}{w}+f'\qtext{in}B_R\minus\b{B_\rho}. \]
Using the curvature assumptions and the Riccati equation, we further obtain
\[ \Hess r=\frac{w'}{w}(g-\ud r\tensor\ud r)\qtext{in}B_R\minus\{o\}. \]
Thus $g_w$ extends smoothly across the origin and $B_R$ is isometric to $B_R^w$.

The radial capacity formula plays an important role in both proofs. In Section~\ref{sec-modelExam}, we follow the idea of P\'olya and Szeg{\accent125 o} \cite{PS51} (see also \cite{BM08,HPR20}) and minimize the weighted $p$-energy over admissible functions constant on each sphere $\pt B_t$, $\rho<t<R$. In this way, we compute explicitly the radial $p$-capacity $\scrC_{A_h,p}(\rho,R)$ and the corresponding capacitary potential. Since the radial capacity is an upper bound for $\Cap_{p,h}(B_\rho,B_R)$, it is natural to estimate the difference between the two capacities as the two balls shrink to $o$.

For $p=2$, $h=0$ and $n\geq3$, Jauregui \cite{J21} showed that for fixed $\lambda>1$, the scalar curvature at $o$ determines the coefficient of $\rho^n$ in the expansion of $\Cap_{2,0}(B_\rho,B_{\lambda\rho})$. He asked whether the radial upper estimate remains sharp at order $\rho^{n+2}$.

The following theorem answers this question for arbitrary $p>1$ and smooth weights without any curvature assumption. Here $T^\circ$ denotes the trace-free part of a symmetric $2$-tensor $T$.

\begin{thm}\label{prop-radial-error}
Let $(M^n,g,\ue^h\ud\mu_g)$ be a smooth weighted manifold with $n\geq2$. Fix $o\in M$, $p>1$ and $\lambda>1$. There exist positive constants $c_1,c_2$ depending only on $n,p,\lambda$ such that, as $\rho\to0^+$,
\[ \frac{\scrC_{A_h,p}(\rho,\lambda\rho)-\Cap_{p,h}(B_\rho,B_{\lambda\rho})}{\ue^{h(o)}\rho^{n-p+2}}
   =\begin{cases}
      &c_1\norm{\grad h(o)}^2+O(\rho^2), &&\grad h(o)\ne0,\\[4pt]
      &c_2\rho^2\norm{\sibb{\Hess h-\frac13\Ric}_o^\circ}^2+O(\rho^4), &&\grad h(o)=0.
   \end{cases} \]
\end{thm}

In particular, for $p=2$, $h=0$ and $n\geq3$, the radial upper estimate is sharp at order $\rho^{n+2}$ if and only if $\Ric_o^\circ=0$ (see Corollary~\ref{corr-jauregui}).

Finally, suppose that $R_0=\infty$ in Theorem~\ref{thm-mainUpper} and that $\calI_{\sigma,p}(\rho,\infty)=\infty$ for some $p>1$ and $\rho>0$. Letting $R$ tend to infinity in \eqref{eq-main-upper-capacity} gives $\Cap_{p,h}(B_\rho)=0$. Hence $M$ is weighted $p$-parabolic. For the unweighted model case, see \cite{T99} and \cite{HMP09}.

By weighted $p$-parabolicity, every weak $p$-supersolution $u$ in $M$ which is bounded from below is constant almost everywhere. By computing the radial capacity $\scrC_{\sigma,p}(\rho,R)$, we obtain the potential 
\[ \varphi_{\rho,R}(r)=1-\frac{\calI_{\sigma,p}(\rho,r)}{\calI_{\sigma,p}(\rho,R)}\quad\forall r\in[\rho,R]. \]
Using $\varphi_{\rho,R}$ as a comparison function after rescaling, we can relax the assumption that $u$ is bounded from below. In fact, every continuous weak supersolution $u$ of $-\laplace_{h,p}u\geq0$ in $M$ satisfying
\[ \liminf_{R\to\infty}\frac{\inf_{B_R}u}{-\calI_{\sigma,p}(\rho,R)}=0 \]
is constant in $M$ (see Theorem~\ref{thm-supersolution-growth}).
Under the curvature assumption for \eqref{eq-main-finite-capacity}, the same conclusion holds with $\sigma_N$ in place of $\sigma$. The growth condition is sharp on weighted models (see the example following Theorem~\ref{thm-supersolution-growth}).

Section~\ref{sec-pre} contains the preliminaries. In Section~\ref{sec-modelExam}, we compute the radial $p$-capacity and the corresponding potential and prove Theorem~\ref{prop-radial-error} in Subsection~\ref{ssec-radial-error}. In Section~\ref{sec-upperBound}, we prove Theorems~\ref{thm-mainUpper} and~\ref{thm-mainLower} in Subsections~\ref{ssec-upperComparison} and~\ref{ssec-lowercompa-profi}, respectively. Finally, in Subsection~\ref{ssec-supersolution-growth}, we apply the radial potential to the Liouville-type problem.

\section{Preliminaries}\label{sec-pre}
\subsection{Weighted manifolds}\label{ssec-weighmfd}
    In this subsection, we recall some basic facts about weighted manifolds and the Laplacian and Hessian comparison theorems.

    Let $(M^n,g)$ be a connected, complete, non-compact Riemannian manifold with $n\ge2$. For a fixed $h\in C^\infty(M)$, we denote $\ud\mu_{h}:=\ue^{h}\ud\mu_{g}$, where $\ud\mu_{g}$ is the standard volume form induced by $g$. So the divergence of a vector field $X$ can be defined by
    \[ \div_h(X):=\div X+\inner{\grad h}{X}. \]
    It is easy to check that, for any $\phi\in C^{\infty}_{0}(M)$,
    \[ \qint{M}{\phi\div_hX}{\mu_h}=-\qint{M}{\ud \phi(X)}{\mu_h}. \]
    Further, the weighted $p$-Laplacian of a function $u$ is given by
    \[ \laplace_{h ,p} u := \div_h(|\grad u|^{p-2}\grad u) = \laplace_p u + |\grad u|^{p-2}\ud h(\grad u). \]
	In particular, when $p=2$, we write $\laplace_h u:=\laplace_{h,2}u=\laplace u+\ud h(\grad u)$.

    For any $N\in\R\minus\{0\}$, the Bakry--\'Emery Ricci curvature with respect to $\ud\mu_h$ is given by
    \[ \Ric_h^{N}:= \Ric-\Hess h -\frac{1}{N}\ud h\tensor\ud h,\qtext{and}\Ric_h^{\infty}:= \Ric-\Hess h. \]

    For a smooth function $u$, the classical Bochner formula shows that
    \[ \frac{1}{2}\laplace\norm{\grad u}^2=\norm{\Hess u}^2+\inner{\grad u}{\grad\laplace u}+\Ric(\grad u,\grad u). \]
    It follows that, for any $N\ne0$,
    \begin{equation}\label{eq-weighted-bochner}
        \begin{aligned}
            \frac{1}{2}\laplace_h\norm{\grad u}^2
            &=\norm{\Hess u}^2+\inner{\grad u}{\grad\laplace_h u}+\Ric_h^\infty(\grad u,\grad u)\\
            &=\norm{\Hess u}^2+\inner{\grad u}{\grad\laplace_h u}+\Ric_h^N(\grad u,\grad u)
                +\frac{\inner{\grad h}{\grad u}^2}{N}.
        \end{aligned}
    \end{equation}

    Fix $o\in M$, write $r(x)=d(o,x)$, and denote the cut locus of $o$ by $\cut{o}$. In $M\minus(\cut{o}\cup\{o\})$, we have $\norm{\grad r}=1$ and $\Hess r(\grad r,\cdot)=0$. Applying \eqref{eq-weighted-bochner} to $r$, we obtain
    \begin{equation}\label{eq-radial-riccati-infty}
        \pt_r(\laplace_h r)=-\norm{\Hess r}^2-\Ric_h^\infty(\grad r,\grad r).
    \end{equation}
    For $N\ne0$, the finite-$N$ form of \eqref{eq-weighted-bochner} gives
    \begin{equation}\label{eq-radial-riccati-finite}
        \pt_r(\laplace_h r)=-\norm{\Hess r}^2-\Ric_h^N(\grad r,\grad r)-\frac{(\pt_r h)^2}{N}.
    \end{equation}

    For any $\xi\in T_oM$ with $\norm{\xi}_g=1$, define the geodesic $\gamma_\xi(t)$ by $\gamma_\xi(t)=\exp_o(t\xi)$, and denote its cut time by $c(\xi)$. The injectivity radius at $o$ is given by
    \[ \inj(o)=\inf_{\xi\in\S^{n-1}}c(\xi). \]
    For $0<t<c(\xi)$, define $J_h(t,\xi):=\ue^{h(\gamma_\xi(t))}J(t,\xi)$, where $J(t,\xi)$ satisfies $\ud\mu_g=J(t,\xi)\ud t\ud\S^{n-1}$. A direct calculation gives
	\begin{equation}\label{eq-polar-identity}
		\pt_t\log J(t,\xi)=\laplace r(\gamma_\xi(t)),\qtext{and}\pt_t\log J_h(t,\xi)=\laplace_h r(\gamma_\xi(t)).
	\end{equation}
	
	For every $t>0$, we define
	\[\h{J}_h(t,\xi)=\begin{cases}
	J_h(t,\xi),&t<c(\xi),\\
	0,&t\ge c(\xi),
	\end{cases}
	\quad A_h(t)=\int_{\S^{n-1}}\widehat J_h(t,\xi) \ud\xi. \]
	For any $G\in L^1(B_R(o),\ud\mu_h)$, integration in polar coordinates gives
	\begin{equation}\label{eq-polarIntegralFormula}
        \qint{B_R(o)}{G}{\mu_h}=\int_{\S^{n-1}}\int_0^R G(\gamma_\xi(t))\h{J}_h(t,\xi)\ud t\ud\xi.
    \end{equation}
	In particular, when $G\equiv 1$, we have
	\[ V_h(R):=\mu_h(B_R(o))=\int_{\S^{n-1}}\int_0^R\h{J}_h(t,\xi)\ud t\ud\xi=\iint{0}{R}{A_h(t)}{t}. \]
	
    Comparing this identity with the coarea formula, we see that $A_h(t)$ is the weighted area of $\pt B_t$ for almost every $t>0$. This holds for every $0<t<\inj(o)$ since $\h{J}_h(t,\xi)=J_h(t,\xi)$ for all $\xi\in\S^{n-1}$.
    For every $t>0$, we have $0<A_h(t)<\infty$: finiteness follows from the exponential map on the compact tangent sphere, and positivity from an open set of directions with $c(\xi)>t$ near a geodesic ray.

    As $t\to0^+$, the distance Laplacians in the normal neighborhood of $o$ satisfy
    \begin{equation}\label{eq-center-laplacian}
        \laplace r(\gamma_\xi(t))=\frac{n-1}{t}+O(t),\quad \laplace_h r(\gamma_\xi(t))=\frac{n-1}{t}+O(1).
    \end{equation}
    Moreover,
    \[ \lim_{t\to0^+}\frac{J_h(t,\xi)}{t^{n-1}}=\ue^{h(o)},\qquad \lim_{t\to0^+}\frac{A_h(t)}{t^{n-1}}=\norm{\S^{n-1}}\ue^{h(o)}. \]
    We remark that the limits are uniform in $\xi$.

    Let $w\in C^\infty([0,R_0))$, where $0<R_0\leq\infty$, satisfy
    \begin{equation}\label{eq-warpedAssumption}
        w(0)=0,\qquad w'(0)=1,\qquad w(t)>0\quad\forall t\in(0,R_0).
    \end{equation}
    Taylor expansion at zero gives, as $t\to0^+$,
    \begin{equation}\label{eq-center-warping}
        w(t)=t+O(t^2),\qquad \frac{w'(t)}{w(t)}=\frac{1}{t}+O(1).
    \end{equation}
    
    The curvature assumptions in the following proposition are imposed in $\set{x:0<r(x)<R_0}\minus\cut{o}$, and the conclusions hold in the same region.

    The upper bound in Proposition~\ref{prop-classicComparison}(i) follows from ordinary Laplacian comparison and $\laplace_h r=\laplace r+\pt_r h$, as in the proof of \cite[Theorem~4.6]{HPR20}. The Laplacian lower bound in Proposition~\ref{prop-classicComparison}(ii) is \cite[(4.13)]{HPR20}. For the Hessian lower bound at a pole, see \cite[Theorem~3.15]{HMP09}.

    \begin{prop}\label{prop-classicComparison}
    Let $w$ satisfy \eqref{eq-warpedAssumption}.
    \begin{enumerate}
    \item[(i)] Let $\theta\in C((0,R_0))$. If
    \[\Ric(\grad r,\grad r)\geq-(n-1)\frac{w''(r)}{w(r)},\qtext{and}\pt_r h\leq\theta(r),\]
    then
    \[\laplace_h r\leq(n-1)\frac{w'(r)}{w(r)}+\theta(r).\]
    \item[(ii)] If $\Sec(\Pi)\leq-w''(r)/w(r)$ for every radial plane $\Pi$, then
    \begin{equation}\label{eq-radial-hessian-comparison}
        \Hess r\geq\frac{w'(r)}{w(r)}(g-\ud r\tensor\ud r)
    \end{equation}
    as quadratic forms. Taking the trace gives
    \[ \laplace r\geq(n-1)\frac{w'(r)}{w(r)}. \]
    \end{enumerate}
    \end{prop}

    To prove \eqref{eq-radial-hessian-comparison} before the cut time, let $Y$ be a normal Jacobi field along the radial geodesic with initial direction $\xi\in\S^{n-1}$ and suppose $Y(0)=0$. For $0<t<\min\{R_0,\cut{\xi}\}$, the Jacobi equation and the curvature assumption in (ii) give
    \[ \deriv{}{t}\sibb{\inner{D_tY}{Y}-\frac{w'}{w}\norm{Y}^2}
       \geq\norm{D_tY-\frac{w'}{w}Y}^2\geq0. \]
    Since $\lim_{t\to0^+}(\inner{D_tY}{Y}-(w'/w)\norm{Y}^2)=0$ and $\inner{D_tY}{Y}=\Hess r(Y,Y)$, we obtain \eqref{eq-radial-hessian-comparison} by integrating over $(0,r)$ and using $\Hess r(\grad r,\cdot)=0$.

\subsection{Weighted \texorpdfstring{$p$}{p}-capacity}\label{ssec-weighCapac}
    Let $\Omega\subset M$ be a domain. For $1\leq p<\infty$, the norm of the weighted Sobolev space $W^{1,p}(\Omega,\ud\mu_h)$ is defined by
	\[ \Norm{u}_{W^{1,p}(\Omega,\ud\mu_h)}:=\sibb{\qint{\Omega}{|u|^{p}}{\mu_h}+\qint{\Omega}{|\grad u|^{p}}{\mu_h}}^{\frac{1}{p}}. \]
	Here $W_{0}^{1,p}(\Omega,\ud\mu_h)$ denotes the closure of $C_0^\infty(\Omega)$ in $W^{1,p}(\Omega,\ud\mu_h)$. In any bounded open set $\Omega\subset M$, the weighted Sobolev spaces coincide with their unweighted counterparts, with equivalent norms, since $\ue^h$ is bounded above and away from zero in $\Omega$.

	For $p>1$, a function $u\in W^{1,p}_{loc}(\Omega,\ud\mu_h)$ is called a $p$-subsolution ($p$-supersolution) in $\Omega$ if for all nonnegative test functions $\phi\in C_0^\infty(\Omega)$,
	\[ \qint{\Omega}{|\grad u|^{p-2}\inner{\grad u}{\grad \phi}}{\mu_h}\leq(\geq) 0. \]
	For any $\xi,\eta\in\R^n$, we have
	\[ \inner{|\xi|^{p-2}\xi-|\eta|^{p-2}\eta}{\xi-\eta}\geq 0, \]
	with equality if and only if $\xi=\eta$. By testing the difference of the weak inequalities with nonnegative $C_0^\infty(\Omega)$ approximations of $(u-v)_+$ and using the equality condition above, we obtain the following weak comparison principle in a bounded domain $\Omega\subset M$: if $u,v\in W^{1,p}(\Omega,\ud\mu_h)$ are a $p$-subsolution and a $p$-supersolution, respectively, and $(u-v)_{+}\in W_{0}^{1,p}(\Omega,\ud\mu_{h})$, then $u\leq v$ almost everywhere in $\Omega$.

	Let $p>1$ and let $K\subset\Omega$ be a bounded subset. The weighted $p$-capacity of $K$ with respect to $\Omega$ is defined by
	\[ \Cap_{p,h}(K,\Omega):=\inf\set{\qint{\Omega}{|\grad u|^p}{\mu_h}:u\in W_{0}^{1,p}(\Omega,\ud\mu_h),u\geq 1\qtext{a.e. near}K}. \]
	Here the inequality is required in an open neighborhood of $K$ in $\Omega$. When $K$ is open, it suffices to require $u\geq1$ almost everywhere in $K$. If we used this condition for arbitrary $K$, then $\Cap_{p,h}(K,\Omega)=0$ if $\mu_h(K)=0$, and hence every such set would have zero capacity. In order to avoid this, we require $u\geq1$ in a neighborhood of $K$. 
	
   Actually, we can require that $0\leq u\leq 1$ almost everywhere in $\Omega$ without changing the value of $\Cap_{p,h}(K,\Omega)$. In fact, for any $u\in W_{0}^{1,p}(\Omega,\ud\mu_h)$, we can define $\hat{u}:=\min\set{1,\max\set{0,u}}$, which is also in $W_{0}^{1,p}(\Omega,\ud\mu_h)$ and satisfies
	\[ \qint{\Omega}{|\grad \hat{u}|^p}{\mu_h}\le\qint{\Omega}{|\grad u|^p}{\mu_h}. \]
	
	Let $K$ and $\Omega$ be bounded smooth domains in $M$, with the closure of $K$ contained in $\Omega$. Set $A:=\Omega\minus\b{K}$, and let $\calT(K,\Omega)\subset W^{1,p}(A,\ud\mu_h)$ consist of functions with traces $1$ on $\pt K$ and $0$ on $\pt\Omega$. By truncation, the infimum may be taken over functions equal to $1$ almost everywhere in $K$. Their restrictions to $A$ belong to $\calT(K,\Omega)$. Conversely, extending any $v\in\calT(K,\Omega)$ by $1$ in $K$ gives a function in $W_0^{1,p}(\Omega,\ud\mu_h)$ with the same energy, since the traces agree on $\pt K$. Thus
	\begin{equation}\label{eq-trace-capacity}
		\Cap_{p,h}(K,\Omega)=\inf_{v\in\calT(K,\Omega)}\qint{A}{\norm{\grad v}^{p}}{\mu_h}.
	\end{equation}
	
	For every $p>1$, a standard variational argument yields a unique minimizer $u\in\calT(K,\Omega)$ satisfying $0\leq u\leq1$ almost everywhere in $A$ (see \cite{HKM06,L19}). Moreover, $u$ satisfies
	\[ \qint{A}{\norm{\grad u}^{p-2}\inner{\grad u}{\grad\phi}}{\mu_h}=0, \]
	for all $\phi\in W_0^{1,p}(A,\ud\mu_h)$. The function $u$ is called the weighted $p$-capacity potential of $(K,\Omega)$.

    For example, let $M=\R^n$, $h=0$ and $0<\rho<R$. By rotational invariance and uniqueness, the capacity potential of $(B_\rho,B_R)$ is radial. Since $u(\rho)=1$, $u(R)=0$ and $(r^{n-1}|u'|^{p-2}u')'=0$ in $(\rho,R)$, we have
    \[ u(r)=\frac{\iint{r}{R}{t^{-\frac{n-1}{p-1}}}{t}}{\iint{\rho}{R}{t^{-\frac{n-1}{p-1}}}{t}},\qquad
       \Cap_{p,0}(B_\rho,B_R)=\norm{\S^{n-1}}\sibb{\iint{\rho}{R}{t^{-\frac{n-1}{p-1}}}{t}}^{1-p}. \]

	Let $K_i\subset\Omega_i$ for $i=0,1$. If $\Omega_{0}\subset \Omega_{1}$ and $K_{0}\supset K_{1}$, then
	\[ \Cap_{p,h}(K_0,\Omega_0)\geq \Cap_{p,h}(K_1,\Omega_1). \]
	Hence, we can define the weighted $p$-capacity of $K$ by
	\[ \Cap_{p,h}(K):=\lim\limits_{R\to\infty}\Cap_{p,h}(K,B_R), \]
	where $B_R$ is the geodesic ball of radius $R$ centered at a fixed point $o\in M$ satisfying $K\subset B_R$.

    The manifold $(M,g,\ud\mu_h)$ is called weighted $p$-parabolic if $\Cap_{p,h}(K)=0$ for every compact set $K\subset M$. Weighted $p$-parabolicity is equivalent to the Liouville property, which states that every weak $p$-supersolution in $M$ which is bounded from below is constant almost everywhere (cf. \cite[Theorem~1.1]{BB24}).

\section{Radial capacity}\label{sec-modelExam}

In Subsection~\ref{ssec-radial-models}, we compute the radial $p$-capacity and show that it coincides with the weighted $p$-capacity on weighted models. In Subsection~\ref{ssec-radial-error}, we estimate the difference between these two capacities on shrinking annuli and prove Theorem~\ref{prop-radial-error}.

\subsection{Radial potentials and weighted models}\label{ssec-radial-models}

    Let $p>1$ be fixed and let $0<\rho<R$. For $v\in W^{1,p}(\rho,R)$ with $v(\rho)=1$ and $v(R)=0$, extend $v\circ r$ by $1$ in the interior of $B_\rho$ and by $0$ outside $B_R$, and still denote the extension by $v$. By a cutoff near $R$, approximation preserving the endpoint values and \eqref{eq-polarIntegralFormula}, we have $v\in W_0^{1,p}(B_R,\ud\mu_h)$ and
    \[ \qint{B_R}{|\grad v|^p}{\mu_h} =\iint{\rho}{R}{|v'(t)|^pA_h(t)}{t}. \]

    We denote the radial capacity by
    \[ \scrC_{A_h,p}(\rho,R) :=\inf\set{\iint{\rho}{R}{|v'(t)|^pA_h(t)}{t}:v\in W^{1,p}(\rho,R),v(\rho)=1,v(R)=0}. \]
    It is easy to check that
    \begin{equation}\label{eq-procapLessCap}
        \Cap_{p,h}(B_\rho,B_R)\leq\scrC_{A_h,p}(\rho,R).
    \end{equation}


    Fix $0<R_0\leq\infty$. For $0<\rho<R<R_0$, we consider the more general capacity associated with a positive measurable function $\sigma$ defined for $t\in(0,R_0)$ such that $\sigma$ and $1/\sigma$ are bounded on every compact subinterval. This capacity is defined by
    \[ \scrC_{\sigma,p}(\rho,R) :=\inf\set{\iint{\rho}{R}{|v'(t)|^p\sigma(t)}{t}:v\in W^{1,p}(\rho,R),v(\rho)=1,v(R)=0}. \]
    We remark that $\scrC_{A_h,p}(\rho,R)=\scrC_{\sigma,p}(\rho,R)$ with $\sigma=A_h$.

    For every admissible $v$, H\"older's inequality gives
    \[ 1=-\iint{\rho}{R}{v'(t)}{t}\leq\sibb{\iint{\rho}{R}{|v'(t)|^p\sigma(t)}{t}}^{\frac{1}{p}}\sibb{\iint{\rho}{R}{\sigma(t)^{-\frac{1}{p-1}}}{t}}^{\frac{p-1}{p}},\]
    and equality holds if and only if $-v'=|v'|=c\sigma^{-1/(p-1)}$ almost everywhere for some constant $c>0$. Taking the infimum, we obtain
    \begin{equation}\label{eq-profile-lower}
        \scrC_{\sigma,p}(\rho,R) \geq\sibb{\iint{\rho}{R}{\sigma(t)^{-\frac{1}{p-1}}}{t}}^{1-p}.
    \end{equation}
    Actually, the lower bound is attained by the function
    \begin{equation}\label{eq-profilePotential}
    \varphi_{\rho,R}(s) :=\frac{\iint{s}{R}{\sigma(t)^{-\frac{1}{p-1}}}{t}} {\iint{\rho}{R}{\sigma(t)^{-\frac{1}{p-1}}}{t}}\quad\forall s\in[\rho,R],
    \end{equation}
    since
    \[ \iint{\rho}{R}{|\varphi'_{\rho,R}(t)|^p\sigma(t)}{t} =\sibb{\iint{\rho}{R}{\sigma(t)^{-\frac{1}{p-1}}}{t}}^{1-p}. \]
    Thus, it holds that
    \[ \scrC_{\sigma,p}(\rho,R) =\sibb{\iint{\rho}{R}{\sigma(t)^{-\frac{1}{p-1}}}{t}}^{1-p}. \]
    Meanwhile, the standard variational argument also gives the uniqueness of the minimizer.

    By \eqref{eq-profilePotential}, the flux is constant almost everywhere in $(\rho,R)$. More precisely, for almost every $s\in(\rho,R)$ we have
    \begin{equation}\label{eq-constFlux}
        \sigma(s)|\varphi'_{\rho,R}(s)|^{p-2}\varphi'_{\rho,R}(s) =-\sibb{\iint{\rho}{R}{\sigma(t)^{-\frac{1}{p-1}}}{t}}^{1-p}.
    \end{equation}
    \begin{rem}
        For $p=2$, this assertion reduces to the classical case recalled in \cite[Section~2]{BM08}, following P\'olya and Szeg{\accent125 o} \cite{PS51}.
    \end{rem}

    For all $0<\rho<R<R_0$, we write
    \[ \calI_{\sigma,p}(\rho,R):=\iint{\rho}{R}{\sigma(t)^{-\frac{1}{p-1}}}{t}. \]
    The above discussion gives $\scrC_{\sigma,p}(\rho,R)=\calI_{\sigma,p}(\rho,R)^{1-p}$. 

    

    Now we consider the weighted model associated with $w$ and $f$, where $w$ satisfies \eqref{eq-warpedAssumption} and $f\in C^1([0,R_0))$. Let
    \[ M_w^n=[0,R_0)\times\S^{n-1},\qquad g_w=\ud r^2+w(r)^2g_{\S^{n-1}},\qquad \ud\mu_f=\ue^{f(r)}\ud\mu_{g_w}, \]
    where $\{0\}\times\S^{n-1}$ is identified with the origin $o$. We define $g_w$ and $\ud\mu_f$ for $r>0$ and denote by $B_R^w$ the ball of radius $R$ centered at $o$. Let $\sigma=\norm{\S^{n-1}}w^{n-1}\ue^f$. Then the weighted volume form, sphere area and ball volume are given by
    \[ \ud\mu_f=\frac{\sigma(r)}{\norm{\S^{n-1}}}\ud r\ud\S^{n-1},\qquad A_f^w(t)=\sigma(t),\qquad V_f^w(R)=\iint{0}{R}{\sigma(t)}{t}. \]
    
    For $0<\rho<R<R_0$, we define the weighted $p$-capacity of $(B_\rho^w,B_R^w)$ by \eqref{eq-trace-capacity} on the annulus $A=B_R^w\minus\b{B_\rho^w}$. We now show that the corresponding potential is radial. For any $u\in\calT(B_\rho^w,B_R^w)$, denote its spherical average by $\b{u}$. Then $\b{u}\in W^{1,p}(\rho,R)$, with $\b{u}(\rho)=1$ and $\b{u}(R)=0$. For almost every $t\in(\rho,R)$,
    \[ \b{u}(t):=\frac1{\norm{\S^{n-1}}}\qint{\S^{n-1}}{u(t,\xi)}{\xi},\quad (\b{u})'(t)=\frac1{\norm{\S^{n-1}}}\qint{\S^{n-1}}{\pt_r u(t,\xi)}{\xi}. \]
   
    Since $|\grad u|_{g_w}\geq|\pt_r u|$, Jensen's inequality shows that
    \[ \qint{A}{|\grad u|^p}{\mu_f}\geq\iint{\rho}{R}{\frac{1}{\norm{\S^{n-1}}}\qint{\S^{n-1}}{|\pt_r u(t,\xi)|^p}{\xi}\sigma(t)}{t}\geq\iint{\rho}{R}{|(\b{u})'(t)|^p\sigma(t)}{t}\geq\scrC_{\sigma,p}(\rho,R). \]
    By \eqref{eq-profilePotential}, equality holds throughout for $u=\varphi_{\rho,R}\circ r$. Thus $\Cap_{p,f}^{M_w^n}(B_\rho^w,B_R^w)=\scrC_{\sigma,p}(\rho,R)$ and $u$ is the unique potential.
    
    Since $\norm{\grad(\varphi_{\rho,R}\circ r)}=\norm{\varphi'_{\rho,R}}\circ r$, the constant flux identity \eqref{eq-constFlux} implies that
    \[ \laplace_{f,p}(\varphi_{\rho,R}\circ r) =\frac1{\sigma(r)}\deriv{}{r} \sibb{\sigma(r)|\varphi'_{\rho,R}(r)|^{p-2}\varphi'_{\rho,R}(r)}=0. \]

    The above argument yields the following proposition. The $p=2$ and unweighted cases were treated in \cite{HPR20} and \cite{HMP09}, respectively.

\begin{prop}[Weighted model capacity]\label{prop-model}
    For the above weighted warped product $(M_w^n,g_w,\ud\mu_f)$, $p>1$ and $0<\rho<R<R_0$, we have
    \[ \Cap_{p,f}^{M_w^n}(B_\rho^w,B_R^w) =\scrC_{\sigma,p}(\rho,R)=\calI_{\sigma,p}(\rho,R)^{1-p},\quad \frac{\Cap_{p,f}^{M_w^n}(B_\rho^w,B_R^w)}{A_f^w(\rho)} =\frac{\scrC_{\sigma,p}(\rho,R)}{\sigma(\rho)}. \]
    And the weighted $p$-capacity potential is $\varphi_{\rho,R}\circ r$.
\end{prop}

\begin{rem}\label{rem-model-infinity}
    If $R_0=\infty$, write $\scrC_{\sigma,p}(\rho,\infty):=\calI_{\sigma,p}(\rho,\infty)^{1-p}$, with $(+\infty)^{1-p}=0$. Letting $R\to\infty$ gives, for every $\rho>0$,
    \[ \Cap_{p,f}^{M_w^n}(B_\rho^w)=\scrC_{\sigma,p}(\rho,\infty). \]
    For a smooth weighted model, it follows from capacity monotonicity that the model is weighted $p$-parabolic if and only if $\calI_{\sigma,p}(\rho,\infty)=\infty$ for some $\rho>0$.
\end{rem}

    Now we list some results about the weighted warped product. For $0<r<R_0$, a direct computation gives
    \[ \Hess r=\frac{w'}w\sibb{g_w-\ud r\tensor\ud r},\qquad \laplace_f r=(n-1)\frac{w'}w+f'=\frac{\sigma'}\sigma. \]
    If $f\in C^2([0,R_0))$, then for any nonzero $X\perp\pt_r$, we have
    \[ \Sec(\pt_r\wedge X)=-\frac{w''}w,\quad \Ric(\pt_r,\pt_r)=-(n-1)\frac{w''}w,\quad\Ric_f^\infty(\pt_r,\pt_r)=-(n-1)\frac{w''}w-f''. \]

\begin{rem}\label{rem-model-examples}
    We first consider $\R^n$ with weight $\ue^h=r^{-\mu}$ for $r\geq1$, where $\mu\in\R$. In both examples, we smoothly extend the weight as a positive radial function inside $B_1$. Substituting $\sigma(r)=\norm{\S^{n-1}}r^{n-1-\mu}$ into the formula in Remark~\ref{rem-model-infinity}, we obtain, for $\rho\geq1$,
    \[ \Cap_{p,h}(B_\rho)=
    \begin{cases}
    &\norm{\S^{n-1}}\sibb{\frac{n-p-\mu}{p-1}}^{p-1}\rho^{n-p-\mu},&\quad\mu<n-p,\\
    &0,&\quad\mu\geq n-p.
    \end{cases} \]
    Hence the model is weighted $p$-parabolic if and only if $\mu\geq n-p$. When $h=0$, this recovers the classical criterion $p\geq n$ for $p$-parabolicity of $\R^n$ (see \cite{SZ02}).

    For the hyperbolic space with $w(r)=\sinh r$ and weight $\ue^h=\ue^{-\mu r}$ for $r\geq1$, we have
    \[ \sigma(r)=\norm{\S^{n-1}}(\sinh r)^{n-1}\ue^{-\mu r},\qquad
       \lim_{r\to\infty}\frac{\sigma(r)}{\ue^{(n-1-\mu)r}}=\frac{\norm{\S^{n-1}}}{2^{n-1}}. \]
    Hence, by Remark~\ref{rem-model-infinity}, the model is weighted $p$-parabolic if and only if $\mu\geq n-1$.
\end{rem}

\subsection{The difference between \texorpdfstring{$\scrC_{A_{h},p}$}{C\_\{A\_h,p\}} and \texorpdfstring{$\Cap_{p,h}$}{Cap\_\{p,h\}}}\label{ssec-radial-error}

By Proposition~\ref{prop-model}, equality holds in \eqref{eq-procapLessCap} on weighted models. We now prove Theorem~\ref{prop-radial-error} on a general weighted manifold.

Fix $\lambda>1$ and set $R:=\lambda\rho<\inj(o)$ and $A:=B_R\minus\b{B_\rho}$. Let $u$ be the weighted $p$-capacity potential of $(B_\rho,B_R)$ and let $\varphi$ be the function in \eqref{eq-profilePotential} with $\sigma=A_h$. We also write $\varphi$ for $\varphi\circ r$ for convenience. Since $A_h|\varphi'|^{p-2}\varphi'$ is constant by \eqref{eq-constFlux}, we have
\begin{equation}\label{eq-radial-residual}
\laplace_{h,p}\varphi=\frac{1}{J_h}\pt_r\sibb{\frac{J_h}{A_h}A_h|\varphi'|^{p-2}\varphi'}=|\varphi'|^{p-2}\varphi'\pt_r\log\frac{J_h}{A_h}.
\end{equation}
Since
\[ \Cap_{p,h}(B_\rho,B_R)\leq\scrC_{A_h,p}(\rho,R)
   =\qint{A}{\norm{\grad\varphi}^p}{\mu_h}, \]
equality holds if and only if $\varphi=u$ in $A$. On the other hand, by \eqref{eq-profilePotential}, we know that
\[ \varphi'(r)=-\frac{A_h(r)^{-\frac1{p-1}}}{\calI_{A_h,p}(\rho,\lambda\rho)}<0 \quad\forall r\in(\rho,\lambda\rho). \]
Thus, by \eqref{eq-radial-residual}, equality holds if and only if $J_h/A_h$ is independent of $r$ in $A$.

To estimate $\pt_r\log J_h(r,\xi)$, we first recall the asymptotic expansion of the mean curvature in \cite[Section~1]{PX09}. Denote by $H(r,\xi)$ the trace of the second fundamental form of $\pt B_r$ at $\exp_o(r\xi)$ with respect to the outward unit normal. In the following expansions, $\Ric$ and $\Hess h$ are evaluated at $o$. As $r\to0^+$, we have
\[ H(r,\xi)=\frac{n-1}{r}-\frac{r}{3}\Ric(\xi,\xi)+O(r^2). \]
Meanwhile, the Taylor expansion gives
\[ \pt_r h(r,\xi)=\inner{\grad h(o)}{\xi}+r\Hess h(\xi,\xi)+O(r^2). \]
Together with \eqref{eq-polar-identity}, the above two identities give
\[\pt_r\log J_h(r,\xi)=\frac{n-1}{r}+\inner{\grad h(o)}{\xi}+r\sibb{\Hess h-\frac{1}{3}\Ric}(\xi,\xi)+O(r^2).\]
Meanwhile, we know that
\[ \pt_{r}\log A_{h}(r)=\frac{A_h'(r)}{A_h(r)}=\frac{1}{A_h(r)}\qint{\S^{n-1}}{\sibb{\pt_r\log J_h(r,\xi)}J_h(r,\xi)}{\xi}. \]
On the other hand, it follows from the divergence theorem that the spherical average of $\inner{\grad h(o)}{\xi}$ is $0$. A direct computation shows that the spherical average of $T(\xi,\xi)$ is $\tr_g T/n$ for any symmetric $2$-tensor $T$ on $T_oM$.
Since $J_h(r,\xi)=\ue^{h(o)}r^{n-1}(1+O(r))$, the above two identities give
\begin{equation}\label{eq-radial-angular}
   \pt_r\log\frac{J_h(r,\xi)}{A_h(r)}=
   \begin{cases}
   &\inner{\grad h(o)}{\xi}+O(r),&&\quad\grad h(o)\ne0,\\
   &r\sibb{\Hess h-\frac{1}{3}\Ric}^\circ(\xi,\xi)+O(r^2),&&\quad\grad h(o)=0.
   \end{cases}
\end{equation}
Here the superscript $\circ$ denotes the trace-free part of a symmetric $2$-tensor $T$, namely $T^\circ=T-\frac{1}{n}(\tr_g T)g$.

Now we denote the two coefficients in \eqref{eq-radial-angular} by
\[ Y_k(\xi):=\begin{cases}
   &\inner{\grad h(o)}{\xi},&\quad k=1,\\
   &\sibb{\Hess h-\frac{1}{3}\Ric}^\circ(\xi,\xi),&\quad k=2.
   \end{cases} \]

In what follows, we take $k=1$ when $\grad h(o)\ne0$ and $k=2$ when $\grad h(o)=0$. Then
\[ \pt_r\log\frac{J_h}{A_h}=r^{k-1}Y_k(\xi)+O(r^k). \]

Set $r=\rho t$. In normal coordinates at $o$, we have
\[ g_{ij}(x)=\delta_{ij}-\frac{1}{3}R_{i\alpha j\beta}(o)x^\alpha x^\beta+O(\norm{x}^3). \]
Since the spherical average of the first-order term in the expansion of $\ue^{h(r\xi)}$ is $0$, it follows that
\[ A_h(r)=r^{n-1}\qint{\S^{n-1}}{\ue^{h(r\xi)}\sqrt{\det(g_{ij}(r\xi))}}{\xi}
   =\ue^{h(o)}\norm{\S^{n-1}}r^{n-1}(1+O(r^2)). \]
Substituting this expansion into \eqref{eq-profilePotential}, we obtain, for $1\leq t\leq\lambda$,
\begin{equation}\label{eq-radial-phi}
   \rho\varphi'(\rho t)=-\frac{\rho A_h(\rho t)^{-\frac{1}{p-1}}}{\calI_{A_h,p}(\rho,\lambda\rho)}
      =-\frac{t^{-\frac{n-1}{p-1}}}{I}+O(\rho^2),
\end{equation}
where $I:=\iint{1}{\lambda}{\tau^{-(n-1)/(p-1)}}{\tau}$.
Further, substituting \eqref{eq-radial-angular} and \eqref{eq-radial-phi} into \eqref{eq-radial-residual} gives
\begin{equation}\label{eq-radial-phi-laplacian}
   \rho^p\laplace_{h,p}\varphi(\rho t,\xi)
      =-\frac{\rho^k t^{k-n}Y_k(\xi)}{I^{p-1}}+O(\rho^{k+1}).
\end{equation}

\begin{proof}[Proof of Theorem~\ref{prop-radial-error}]
Since $\varphi$ and $u$ are the potential functions of $\scrC_{A_h,p}(\rho,\lambda\rho)$ and $\Cap_{p,h}(B_\rho,B_{\lambda\rho})$, respectively, we have
\[ \scrC_{A_h,p}(\rho,\lambda\rho)-\Cap_{p,h}(B_\rho,B_{\lambda\rho})
   =\qint{A}{\sibb{\norm{\grad\varphi}^p-\norm{\grad u}^p}}{\mu_h}. \]
We first estimate the error in replacing $u$ by a function $v\in C^2(\b{A})$ with $v=u$ on $\pt A=\pt(B_{\lambda\rho}\minus \b{B_\rho})$ and $\norm{\grad v}>0$ in $\b{A}$. Since $u$ is the minimizer, the convexity and the divergence theorem give
\begin{equation}\label{eq-gv-gu-estimate}
0\leq\qint{A}{\sibb{\norm{\grad v}^p-\norm{\grad u}^p}}{\mu_h}\leq p\qint{A}{\norm{\grad v}^{p-2}\inner{\grad v}{\grad v-\grad u}}{\mu_h}=p\qint{A}{(u-v)\laplace_{h,p}v}{\mu_h}.
\end{equation}
In Lemma~\ref{lem-radial-correction} below, we will construct such a function $v$ satisfying
\begin{equation}\label{eq-radial-correction-requirement}
u-v=O(\rho^{k+1}),\qquad \rho^p\laplace_{h,p}v=O(\rho^{k+1})\qtext{in}A.
\end{equation}
More precisely, we take
\[ v(\rho t,\xi)=\varphi(\rho t)-\rho^k\frac{\psi_k(t)Y_k(\xi)}{I}, \]
where $\psi_k$ is a positive function on the interval $(1,\lambda)$ and vanishes at $1$ and $\lambda$. We will obtain the second estimate in \eqref{eq-radial-correction-requirement} by choosing $\psi_k$ to cancel the term of order $\rho^k$ in \eqref{eq-radial-phi-laplacian}. And the first estimate in \eqref{eq-radial-correction-requirement} follows from the comparison principle.

Since $\mu_h(A)=O(\rho^n)$, these two estimates give
\[ p\qint{A}{(u-v)\laplace_{h,p}v}{\mu_h}
   \leq C\rho^{k+1}\rho^{k+1-p}\mu_h(A)=O(\rho^{n-p+2k+2}). \]
Combining this estimate with Lemma~\ref{lem-radial-energy}, we obtain
\begin{equation}\label{eq-radial-energy-remainder}
\frac{\scrC_{A_h,p}(\rho,\lambda\rho)-\Cap_{p,h}(B_\rho,B_{\lambda\rho})}{\ue^{h(o)}\rho^{n-p}}=\frac{p\rho^{2k}}{2I^p}\iint{1}{\lambda}{t^{k-1}\psi_k(t)}{t}\qint{\S^{n-1}}{Y_k(\xi)^2}{\xi}+O(\rho^{2k+2}).
\end{equation}

Finally, dividing \eqref{eq-radial-energy-remainder} by $\rho^2$ and applying Lemma~\ref{lem-spherical-moments} for $k=1,2$, we obtain the two cases of Theorem~\ref{prop-radial-error} with
\[ c_1=\frac{p\norm{\S^{n-1}}}{2nI^p}\iint{1}{\lambda}{\psi_1(t)}{t},\qquad
   c_2=\frac{p\norm{\S^{n-1}}}{n(n+2)I^p}\iint{1}{\lambda}{t\psi_2(t)}{t}. \]
By Lemma~\ref{lem-radial-correction}, both constants are positive and depend only on $n,p,\lambda$.
\end{proof}

We now prove the three lemmas used above. First, we illustrate how to choose $v$. By \eqref{eq-gv-gu-estimate}, we have
\[ 0\leq\frac{1}{\rho^{n-p}\ue^{h(o)}}\qint{A}{\sibb{\norm{\grad v}^p-\norm{\grad u}^p}}{\mu_h}\leq C\Norm{u-v}_{L^\infty(A)}\Norm{\rho^p\laplace_{h,p}v}_{L^\infty(A)}. \]
If $\Norm{u-v}_{\infty}$ and $\Norm{\rho^p\laplace_{h,p}v}_{\infty}$ were estimated only to order $O(\rho^k)$ or worse, the coefficient of $\rho^{2k}$ in \eqref{eq-radial-energy-remainder} could not be determined from these estimates. In order to obtain the order required in \eqref{eq-radial-correction-requirement}, we try to cancel the leading term in \eqref{eq-radial-phi-laplacian} by requiring that
\[ \rho^p\sibb{\laplace_{h,p}v-\laplace_{h,p}\varphi}(\rho t,\xi)=\frac{\rho^k t^{k-n}Y_k(\xi)}{I^{p-1}}+O(\rho^{k+1}). \]
Since the metric is approximately Euclidean near $o$, we consider the Euclidean $p$-capacity potential $\varphi_{1,\lambda}$ on the annulus $1<t<\lambda$. Since $Y_k$ is a spherical harmonic, we need only determine the radial factor $\psi_k$ in the following choice of $v$.

\begin{lem}\label{lem-radial-correction}
Let $k\in\{1,2\}$ be as above. There exists a function $\psi_k\in C^\infty([1,\lambda])$ depending only on $n,p,\lambda$ and $k$ such that $\psi_k>0$ in $(1,\lambda)$, $\psi_k(1)=\psi_k(\lambda)=0$ and the function
\[ v(\rho t,\xi)=\varphi(\rho t)-\rho^k\frac{\psi_k(t)Y_k(\xi)}{I} \]
satisfies $v=u$ on $\pt A$. Moreover, for any sufficiently small $\rho$, $\norm{\grad v}>0$ in $\b{A}$, and $u-v=O(\rho^{k+1})$ and $\rho^p\laplace_{h,p}v=O(\rho^{k+1})$ in $A$.
\end{lem}

\begin{proof}
In this proof, $\varphi$ denotes the potential in \eqref{eq-profilePotential} with $\sigma=A_h$ on $[\rho,\lambda\rho]$. $\varphi_{1,\lambda}$ denotes the potential in \eqref{eq-profilePotential} with $\sigma(t)=t^{n-1}$ on $[1,\lambda]$, namely
\[ \varphi_{1,\lambda}(t):=\frac{1}{I}\iint{t}{\lambda}{s^{-\frac{n-1}{p-1}}}{s},\quad\forall t\in[1,\lambda]. \]
Differentiating this formula and using \eqref{eq-radial-phi}, we obtain
\begin{equation}\label{eq-estimate-phi-phi-1-lambda}
   \rho\varphi'(\rho t)=\varphi_{1,\lambda}'(t)+O(\rho^2),\qquad \varphi_{1,\lambda}'(t)=-\frac{t^{-\frac{n-1}{p-1}}}{I}.
\end{equation}
Since $A_h(r)/r^{n-1}$ admits a smooth even extension across $r=0$, the error in \eqref{eq-estimate-phi-phi-1-lambda} is $O(\rho^2)$ in $C^1([1,\lambda])$.

For fixed $\rho>0$, let $x=t\xi$ and write
\[ (g_\rho)_{ij}(x):=g_{ij}(\rho x)=\delta_{ij}+O(\rho^2),\qquad h_\rho(x):=h(\rho x)=h(o)+O(\rho)\qtext{in}C^1(\{1\leq|x|\leq\lambda\}). \]
The pullback of $g$ under $x\mapsto\rho x$ is $\rho^2g_\rho$. For any smooth function $F$ and vector field $X$, we have
\[ \grad^{\rho^2g_\rho}F=\rho^{-2}\grad^{g_\rho}F,\qquad\norm{\grad^{\rho^2g_\rho}F}_{\rho^2g_\rho}=\rho^{-1}\norm{\grad^{g_\rho}F}_{g_\rho},\qquad \div^{\rho^2g_\rho}_{h_\rho}X=\div^{g_\rho}_{h_\rho}X. \]
Thus, for any $F\in C^2(A)$ with $\norm{\grad F}>0$ in $A$, we obtain
\begin{equation}\label{eq-radial-scaling}
   \rho^p(\laplace_{h,p}F)(\rho x)
   =\rho^p\laplace^{\rho^2g_\rho}_{h_\rho,p}\sibb{F(\rho \cdot)}(x)
   =\laplace^{g_\rho}_{h_\rho,p}\sibb{F(\rho \cdot)}(x).
\end{equation}

In order to determine $\psi_k$, we compute the coefficient of $\rho^k$. We claim that for any fixed $\psi_k\in C^\infty([1,\lambda])$,
\begin{equation}\label{eq-lemma-radial-correction-claim}
\rho^p\sibb{\laplace_{h,p}v-\laplace_{h,p}\varphi}(\rho t,\xi)=\rho^k\eval{\deriv{}{s}}{s=0}\laplace_p^{\R^n}\sibb{\varphi_{1,\lambda}(t)-s\frac{\psi_k(t)Y_k(\xi)}{I}}+O(\rho^{k+1}).
\end{equation}
Assuming that the claim holds, we can cancel the leading term in \eqref{eq-radial-phi-laplacian} by choosing $\psi_k$ so that the right-hand side in \eqref{eq-lemma-radial-correction-claim} equals $\rho^{k}t^{k-n}Y_k(\xi)/I^{p-1}$.
Meanwhile, for any symmetric $2$-tensor $T$ on $T_oM$, a direct calculation gives
\[ \laplace_{\S^{n-1}}\xi_i=-(n-1)\xi_i,\qquad \laplace_{\S^{n-1}}\sibb{T(\xi,\xi)}=2\tr_g T-2nT(\xi,\xi). \]
Thus $\laplace_{\S^{n-1}}Y_k=-k(k+n-2)Y_k$, and hence it holds that
\[\begin{aligned}
   &\eval{\deriv{}{s}}{s=0}\laplace_p^{\R^n}\sibb{\varphi_{1,\lambda}(t)-s\frac{\psi_k(t)Y_k(\xi)}{I}}
   =-\frac1I\div\sibb{\norm{\varphi_{1,\lambda}'}^{p-2}\sibb{\grad(\psi_kY_k)+(p-2)\psi_k'Y_k \pt_t}}\\
   &\qquad=\frac{t^{1-n}Y_k(\xi)}{I^{p-1}}\sibb{-(p-1)(t^{\frac{n-1}{p-1}}\psi_k')'+k(k+n-2)t^{\frac{n-1}{p-1}-2}\psi_k}.
\end{aligned}\]
So it suffices to take $\psi_k$ to be the solution of the following ODE in $[1,\lambda]$.
\begin{equation}\label{eq-radial-ode}
   -(p-1)(t^{\frac{n-1}{p-1}}\psi_k')'+k(k+n-2)t^{\frac{n-1}{p-1}-2}\psi_k=t^{k-1},\qquad \psi_k(1)=\psi_k(\lambda)=0.
\end{equation}
The Dirichlet problem \eqref{eq-radial-ode} has a unique smooth solution, and $\psi_k>0$ in $(1,\lambda)$ by the maximum principle.

To verify the claim \eqref{eq-lemma-radial-correction-claim}, we define a family of functions $v_s$ for $s\in[0,1]$ by
\begin{equation}\label{eq-radial-family}
v_s(\rho t,\xi)=\varphi(\rho t)-s\rho^k\frac{\psi_k(t)Y_k(\xi)}{I}.
\end{equation}
For fixed $x=t\xi$, define $F_\rho(s):=\laplace^{g_\rho}_{h_\rho,p}\sibb{v_s(\rho \cdot)}(x)$. For any sufficiently small $\rho$, Taylor's formula and \eqref{eq-radial-scaling} give
\[ \rho^p\sibb{\laplace_{h,p}v_s-\laplace_{h,p}\varphi}(\rho t,\xi)
   =F_\rho(s)-F_\rho(0)=sF_\rho'(0)+\iint{0}{s}{(s-\tau)F_\rho''(\tau)}{\tau}. \]
First, we compute $F_\rho'(0)$. Differentiating \eqref{eq-radial-family} gives
\[ \eval{\pt_s\norm{\grad^{g_\rho}\sibb{v_s(\rho \cdot)}}_{g_\rho}^{p-2}}{s=0}
   =-\frac{(p-2)\rho^k}{I}\norm{\rho\varphi'(\rho t)}^{p-4}\rho\varphi'(\rho t)\psi_k'Y_k. \]
Since the weighted divergence $\div^{g_\rho}_{h_\rho}$ is linear, it follows that
\[\begin{aligned}
   F_\rho'(0)&=\div^{g_\rho}_{h_\rho}\sibb{\eval{\pt_s\sibb{\norm{\grad^{g_\rho}\sibb{v_s(\rho \cdot)}}_{g_\rho}^{p-2}\grad^{g_\rho}\sibb{v_s(\rho \cdot)}}}{s=0}}\\
   &=-\frac{\rho^k}{I}\div^{g_\rho}_{h_\rho}\sibb{\norm{\rho\varphi'(\rho t)}^{p-2}\grad^{g_\rho}(\psi_kY_k)+(p-2)\norm{\rho\varphi'(\rho t)}^{p-4}\sibb{\rho\varphi'(\rho t)}^2\psi_k'Y_k \pt_t}\\
   &=-\frac{\rho^k}{I}\div^{g_\rho}_{h_\rho}\sibb{\norm{\rho\varphi'(\rho t)}^{p-2}\sibb{\grad^{g_\rho}(\psi_kY_k)+(p-2)\psi_k'Y_k \pt_t}}.
\end{aligned}\]
Since $A_h(r)/r^{n-1}$ is smooth near $r=0$ with vanishing first derivative, we use \eqref{eq-radial-phi} and the estimates for $g_\rho$ and $h_\rho$ to obtain
\[\begin{aligned}
   F_\rho'(0)&=-\frac{\rho^k}{I}\div\sibb{\norm{\varphi_{1,\lambda}'}^{p-2}
     \sibb{\grad(\psi_kY_k)+(p-2)\psi_k'Y_k \pt_t}}+O(\rho^{k+1})\\
   &=\rho^k\eval{\deriv{}{s}}{s=0}\laplace_p^{\R^n}\sibb{\varphi_{1,\lambda}(t)-s\frac{\psi_k(t)Y_k(\xi)}{I}}+O(\rho^{k+1}).
\end{aligned}\]

To estimate the second term, we first note that for sufficiently small $\rho>0$,
\[ \norm{\pt_t v_s(\rho t,\xi)}\geq\frac{\lambda^{-\frac{n-1}{p-1}}}{2I}>0,\qquad \Norm{v_s(\rho \cdot)}_{C^2}\leq C,\qquad \Norm{\pt_s v_s(\rho \cdot)}_{C^2}\leq C\rho^k, \]
uniformly for $s\in[0,1]$, $t\in[1,\lambda]$ and $\xi\in\S^{n-1}$.
In the following computation, we take gradients, lengths and inner products with respect to $g_\rho$. Since $\pt_s\grad\sibb{v_s(\rho \cdot)}=-\frac{\rho^k}{I}\grad(\psi_kY_k)$, it follows that
\[\pt_s\norm{\grad\sibb{v_s(\rho \cdot)}}^{p-2}=-\frac{(p-2)\rho^k}{I}\norm{\grad\sibb{v_s(\rho \cdot)}}^{p-4}\inner{\grad\sibb{v_s(\rho \cdot)}}{\grad(\psi_kY_k)}.\]
Further, a direct calculation gives
\[\begin{aligned}
   \pt_s^2\norm{\grad\sibb{v_s(\rho \cdot)}}^{p-2}
   &= \frac{(p-2)(p-4)\rho^{2k}}{I^2}\norm{\grad\sibb{v_s(\rho \cdot)}}^{p-6}\inner{\grad\sibb{v_s(\rho \cdot)}}{\grad(\psi_kY_k)}^2\\
   &\quad+\frac{(p-2)\rho^{2k}}{I^2}\norm{\grad\sibb{v_s(\rho \cdot)}}^{p-4}\norm{\grad(\psi_kY_k)}^2.
\end{aligned}\]
Since $\norm{\grad\sibb{v_s(\rho \cdot)}}\geq\norm{\pt_t v_s(\rho t,\xi)}\geq c>0$, it follows that  
\[ \Norm{\pt_s\norm{\grad\sibb{v_s(\rho \cdot)}}^{p-2}}_{C^1}\leq C\rho^k,\qquad \Norm{\pt_s^2\norm{\grad\sibb{v_s(\rho \cdot)}}^{p-2}}_{C^1}\leq C\rho^{2k}. \]
Hence, we have
\[F_\rho''(s)=\div^{g_\rho}_{h_\rho}\sibb{\sibb{\pt_s^2\norm{\grad\sibb{v_s(\rho \cdot)}}^{p-2}}\grad\sibb{v_s(\rho \cdot)}}-\frac{2\rho^k}{I}\div^{g_\rho}_{h_\rho}\sibb{\sibb{\pt_s\norm{\grad\sibb{v_s(\rho \cdot)}}^{p-2}}\grad(\psi_kY_k)},\]
which yields
\[ \norm{F_\rho''(s)}\leq C\sibb{\Norm{\pt_s^2\norm{\grad\sibb{v_s(\rho \cdot)}}^{p-2}}_{C^1}+\rho^k\Norm{\pt_s\norm{\grad\sibb{v_s(\rho \cdot)}}^{p-2}}_{C^1}}\leq C\rho^{2k}. \]
Thus it follows that
\[ \norm{\iint{0}{s}{(s-\tau)F_\rho''(\tau)}{\tau}}\leq C\rho^{2k}\iint{0}{s}{(s-\tau)}{\tau}=\frac{Cs^2}{2}\rho^{2k}, \]
which proves the claim.

It remains to prove the estimates for $v$. By \eqref{eq-radial-ode} and \eqref{eq-radial-phi-laplacian}, we have
\begin{equation}\label{eq-radial-correction}
   \rho^p\laplace_{h,p}v_s(\rho t,\xi)=F_\rho(0)+sF_\rho'(0)+O(\rho^{2k})=-(1-s)\frac{\rho^k t^{k-n}Y_k(\xi)}{I^{p-1}}+O(\rho^{k+1}),
\end{equation}
uniformly for any $s\in[0,1]$ and $t\in[1,\lambda]$. Taking $s=1$, we obtain
\begin{equation}\label{eq-c0-define}
   \rho\norm{\grad v}\geq\norm{\pt_t v(\rho t,\xi)}>0\qtext{in}\b{A},\qquad \rho^p\norm{\laplace_{h,p}v}\leq C_0\rho^{k+1}\qtext{in}A,
\end{equation}
where $C_0>0$ is independent of $\rho$, $t$ and $\xi$.

For the estimate of $u-v$, define the comparison functions
\[ v_\pm(\rho t,\xi):=v(\rho t,\xi)\pm C\rho^{k+1}(\lambda^2-t^2),\qquad \forall t\in[1,\lambda], \]
where $C>0$ will be chosen below. By \eqref{eq-estimate-phi-phi-1-lambda}, we obtain 
\[\begin{aligned}
   \grad\sibb{v(\rho \cdot)}=\rho\varphi'(\rho t)\pt_t-\frac{\rho^k}{I}\grad(\psi_kY_k)=\varphi_{1,\lambda}'(t)\pt_t+O(\rho^k),\quad
   \grad\sibb{v_\pm(\rho \cdot)}=\grad\sibb{v(\rho \cdot)}\mp 2C\rho^{k+1}t\pt_t.
\end{aligned}\]
Since $\norm{\varphi_{1,\lambda}'}$ is bounded above and away from zero, for each fixed $C$ we obtain the following $C^1$ expansion on the rescaled annulus.
\[\begin{aligned}
   &\norm{\grad\sibb{v_\pm(\rho \cdot)}}^{p-2}\grad\sibb{v_\pm(\rho \cdot)}
   -\norm{\grad\sibb{v(\rho \cdot)}}^{p-2}\grad\sibb{v(\rho \cdot)}\\
   =&\mp 2C\rho^{k+1}t\sibb{\norm{\grad\sibb{v(\rho \cdot)}}^{p-2}\pt_t+(p-2)\norm{\grad\sibb{v(\rho \cdot)}}^{p-4}\pt_t v(\rho t,\xi)\grad\sibb{v(\rho \cdot)}}+O(\rho^{2k+2})\\
   =&\mp 2C(p-1)\rho^{k+1}t\norm{\varphi_{1,\lambda}'(t)}^{p-2}\pt_t+O(\rho^{2k+1}).
\end{aligned}\]
Since $\div^{g_\rho}_{h_\rho}\pt_t=\rho\sibb{\pt_r\log J_h}(\rho t,\xi)=(n-1)/t+O(\rho)$, we have
\[\begin{aligned}
   \rho^p\sibb{\laplace_{h,p}v_\pm-\laplace_{h,p}v}(\rho t,\xi)
   &=\mp 2C(p-1)\rho^{k+1}\div^{g_\rho}_{h_\rho}\sibb{t\norm{\varphi_{1,\lambda}'(t)}^{p-2}\pt_t}+O(\rho^{2k+1})\\
   &=\mp 2C(p-1)\rho^{k+1}\sibb{\pt_t\sibb{t\norm{\varphi_{1,\lambda}'(t)}^{p-2}}+(n-1)\norm{\varphi_{1,\lambda}'(t)}^{p-2}}+O(\rho^{k+2})\\
   &=\mp 2C(p-1)\rho^{k+1}\sibb{n-\frac{(n-1)(p-2)}{p-1}}\norm{\varphi_{1,\lambda}'(t)}^{p-2}+O(\rho^{k+2})\\
   &=\mp 2C(n+p-2)\rho^{k+1}\norm{\varphi_{1,\lambda}'(t)}^{p-2}+O(\rho^{k+2}).
\end{aligned}\]
Fix $C>0$ such that $2C(n+p-2)\min_{[1,\lambda]}\norm{\varphi_{1,\lambda}'}^{p-2}>C_0$ in \eqref{eq-c0-define}. Then for sufficiently small $\rho$,
\[ \pm\rho^p\laplace_{h,p}v_\pm\leq\rho^{k+1}\sibb{C_0-2C(n+p-2)\norm{\varphi_{1,\lambda}'(t)}^{p-2}+O(\rho)}<0\qtext{in}A. \]
Since
\[ v_\pm=1\pm C\rho^{k+1}(\lambda^2-1)\qtext{on}\pt B_\rho,\qquad v_\pm=0\qtext{on}\pt B_{\lambda\rho}, \]
we have $v_-\leq u\leq v_+$ on $\pt A$. By the weak comparison principle, it follows that $v_-\leq u\leq v_+$ in $A$, which gives
\[ \norm{u-v}\leq C\rho^{k+1}(\lambda^2-t^2)\leq C(\lambda^2-1)\rho^{k+1}. \]
Thus the proof is complete.
\end{proof}

\begin{lem}\label{lem-radial-energy}
Let $v$ be as in Lemma~\ref{lem-radial-correction}. Then
\[\frac{1}{\ue^{h(o)}\rho^{n-p}}\qint{A}{\sibb{\norm{\grad\varphi}^p-\norm{\grad v}^p}}{\mu_h}=\frac{p\rho^{2k}}{2I^p}\iint{1}{\lambda}{t^{k-1}\psi_k(t)}{t}\qint{\S^{n-1}}{Y_k(\xi)^2}{\xi}+O(\rho^{2k+2}).\]
\end{lem}

\begin{proof}
Let $v_s=(1-s)\varphi+sv$ as in the proof of Lemma~\ref{lem-radial-correction}. It follows that $\pt_{s} v_{s}(\rho t,\xi)=-\rho^{k}\psi_{k}(t)Y_{k}(\xi)/I$ for $\xi\in\S^{n-1}$ and $t\in[1,\lambda]$, so $\pt_{s} v_{s}$ vanishes on $\pt A$. 
Thus, using the divergence theorem, we obtain
\[\begin{aligned}
   \qint{A}{\sibb{\norm{\grad\varphi}^p-\norm{\grad v}^p}}{\mu_h}&=-\int_0^1\deriv{}{s}\qint{A}{\norm{\grad v_s}^p}{\mu_h}\ud s=-p\int_0^1\qint{A}{\norm{\grad v_s}^{p-2}\inner{\grad v_s}{\grad(\pt_s v_s)}}{\mu_h}\ud s\\
   &=p\int_0^1\qint{A}{(\pt_s v_s)\laplace_{h,p}v_s}{\mu_h} \ud s=-\frac{p\rho^k}{I}\int_0^1\qint{A}{\psi_k(t)Y_k(\xi)\laplace_{h,p}v_s}{\mu_h} \ud s.
\end{aligned}\]
Together with \eqref{eq-radial-correction}, it gives
\begin{equation}\label{eq-radial-first-variation}
\begin{aligned}
   \frac{1}{\ue^{h(o)}\rho^{n-p}}\qint{A}{\sibb{\norm{\grad\varphi}^p-\norm{\grad v}^p}}{\mu_h}
   &=\frac{p\rho^{2k}}{2I^p\ue^{h(o)}\rho^n}\qint{A}{t^{k-n}\psi_k(t)Y_k(\xi)^2}{\mu_h}+O(\rho^{2k+1})\\
   &=\frac{p\rho^{2k}}{2I^p}\iint{1}{\lambda}{t^{k-1}\psi_k(t)}{t}\qint{\S^{n-1}}{Y_k(\xi)^2}{\xi}+O(\rho^{2k+1}).
\end{aligned}
\end{equation}

It remains to show that the remainder of \eqref{eq-radial-first-variation} is $O(\rho^{2k+2})$. 
Using $\iint{0}{1}{(1-s)}{s}=1/2$, we have
\[\begin{aligned}
   &-\frac{p\rho^k}{I\ue^{h(o)}\rho^{n-p}}\int_0^1\qint{A}{\psi_k(t)Y_k(\xi)\laplace_{h,p}v_s}{\mu_h}\ud s
   -\frac{p\rho^{2k}}{2I^p\ue^{h(o)}\rho^n}\qint{A}{t^{k-n}\psi_k(t)Y_k(\xi)^2}{\mu_h}\\
   =&\frac{1}{\ue^{h(o)}\rho^{n-p}}\qint{A}{\sibb{\norm{\grad\varphi}^p-\norm{\grad v}^p}}{\mu_h}
   -\frac{p\rho^{2k}}{2I^p}\int_1^\lambda t^{k-1}\psi_k(t)\qint{\S^{n-1}}{\frac{Y_k(\xi)^2J_h(\rho t,\xi)}{\ue^{h(o)}(\rho t)^{n-1}}}{\xi}\ud t.
\end{aligned}\]
So the remainder can be written as $E_1+E_2$, where
\[\begin{aligned}
   E_1&:=-\frac{p\rho^k}{I\ue^{h(o)}\rho^n}\int_0^1\qint{A}{\psi_k(t)Y_k(\xi)R(\rho,s,t,\xi)}{\mu_h}\ud s,\\
   E_2&:=\frac{p\rho^{2k}}{2I^p}\int_1^\lambda t^{k-1}\psi_k(t)
   \qint{\S^{n-1}}{Y_k(\xi)^2\sibb{\frac{J_h(\rho t,\xi)}{\ue^{h(o)}(\rho t)^{n-1}}-1}}{\xi}\ud t.
\end{aligned}\]
Here $R$ is the remainder in \eqref{eq-radial-correction}, namely
\[ R(\rho,s,t,\xi):=\rho^p\laplace_{h,p}v_s(\rho t,\xi)+(1-s)\frac{\rho^k t^{k-n}Y_k(\xi)}{I^{p-1}}=O(\rho^{k+1}). \]

We first estimate $E_2$. For sufficiently small $\rho>0$, we have
\[ \qint{\S^{n-1}}{Y_k(\xi)^2\sibb{\frac{J_h(\rho t,\xi)}{\ue^{h(o)}(\rho t)^{n-1}}-1}}{\xi}
   =\qint{\S^{n-1}}{Y_k(\xi)^2\sibb{\ue^{h(\rho t\xi)-h(o)}\sqrt{\det(g_{ij}(\rho t\xi))}-1}}{\xi}. \]
Since $Y_k^2(\xi)=Y_k(-\xi)^2$, we know that the right-hand side is a smooth even function of $\rho$ and hence its first derivative at zero vanishes. 
Since its value at $\rho=0$ is zero, we obtain
\[ \qint{\S^{n-1}}{Y_k(\xi)^2\sibb{\frac{J_h(\rho t,\xi)}{\ue^{h(o)}(\rho t)^{n-1}}-1}}{\xi}=O(\rho^2). \]
It follows that $E_2=\rho^{2k}O(\rho^2)=O(\rho^{2k+2})$.

Since $R=O(\rho^{k+1})$ and $\ud\mu_h=\ue^{h(o)}\rho^nt^{n-1}\sibb{1+O(\rho)}\ud t\ud\xi$, we have
\[ E_1=-\frac{p\rho^k}{I}\int_0^1\int_1^\lambda t^{n-1}\psi_k(t)\qint{\S^{n-1}}{Y_k(\xi)R(\rho,s,t,\xi)}{\xi} \ud t \ud s+O(\rho^{2k+2}). \]
To conclude that $E_1=O(\rho^{2k+2})$, it suffices to prove that
\[ \qint{\S^{n-1}}{Y_k(\xi)R(\rho,s,t,\xi)}{\xi}=O(\rho^{k+2}), \]
uniformly for $s$ and $t$.

Indeed, for $\rho>0$ sufficiently small and $1\leq\tau\leq\lambda$, we have
\[ \frac{A_h(\rho\tau)}{\rho^{n-1}}=\tau^{n-1}\qint{\S^{n-1}}{\ue^{h(\rho\tau\xi)}\sqrt{\det(g_{ij}(\rho\tau\xi))}}{\xi}. \]
Thus there exists a smooth positive even function of $\rho$ defined near $0$ that agrees with $A_h(\rho\tau)/\rho^{n-1}$ for all sufficiently small $\rho>0$. Indeed, the right-hand side defines such a function by replacing $\xi$ by $-\xi$. For sufficiently small $\rho>0$, \eqref{eq-profilePotential} gives
\[ \varphi_{\rho,\lambda\rho}(\rho t)
   =\frac{\displaystyle\iint{t}{\lambda}{\sibb{\frac{A_h(\rho\tau)}{\rho^{n-1}}}^{-\frac1{p-1}}}{\tau}}
         {\displaystyle\iint{1}{\lambda}{\sibb{\frac{A_h(\rho\tau)}{\rho^{n-1}}}^{-\frac1{p-1}}}{\tau}}. \]
Thus $\rho\mapsto\varphi_{\rho,\lambda\rho}(\rho t)$ admits a smooth even extension in $\rho$ across $\rho=0$. We still keep the notation $\varphi(\rho t)$ for this extension, and thus 
\[ \varphi(-\rho t)=\varphi(\rho t),\qquad \eval{\pt_t\varphi(\rho t)}{\rho=0}=-\frac{t^{-\frac{n-1}{p-1}}}{I}. \]
Thus, substituting the even extension of $\varphi(\rho t)$ into \eqref{eq-radial-family} gives a smooth extension of $\rho\mapsto v_s(\rho t,\xi)$ across $\rho=0$. Since $Y_k(-\xi)=(-1)^kY_k(\xi)$, we obtain
\[ v_s(-\rho t,\xi)=\varphi(-\rho t)-s(-\rho)^k\frac{\psi_k(t)Y_k(\xi)}{I}
   =\varphi(\rho t)-s\rho^k\frac{\psi_k(t)Y_k(-\xi)}{I}=v_s(\rho t,-\xi). \]
For sufficiently small $\rho>0$, we use the convention
\[ (\laplace_{h,p}v_s)(-\rho t,\xi):=(\laplace_{h,p}v_s)(\rho t,-\xi). \]
Then, by \eqref{eq-radial-scaling}, for sufficiently small $\rho\ne0$, we have
\[ |\rho|^p(\laplace_{h,p}v_s)(\rho t,\xi)=\laplace^{g_\rho}_{h_\rho,p}\sibb{v_s(\rho \cdot)}(t\xi). \]
And so we take this as the extension of the first term of $R$ across $\rho=0$. And next we will show that this extension is smooth in $\rho$.
Differentiating \eqref{eq-radial-family} gives
\[ \eval{\pt_t v_s(\rho t,\xi)}{\rho=0}=\eval{\pt_t\varphi(\rho t)}{\rho=0}=-\frac{t^{-\frac{n-1}{p-1}}}{I}\ne0. \]
Hence $\grad^{g_\rho}\sibb{v_s(\rho \cdot)}(t\xi)\ne0$ for sufficiently small $\rho$. And so the weighted $p$-Laplacian $\laplace^{g_\rho}_{h_\rho,p}\sibb{v_s(\rho \cdot)}(t\xi)$ is well defined. Therefore, it gives a smooth extension of $|\rho|^p(\laplace_{h,p}v_s)(\rho t,\xi)$ across $\rho=0$ as desired. Hence, together with $(-\rho)^kY_k(\xi)=\rho^kY_k(-\xi)$, this gives a smooth extension of $R$ satisfying
\[ R(-\rho,s,t,\xi)=R(\rho,s,t,-\xi). \]
Since $R=O(\rho^{k+1})$, Taylor's formula gives $R(\rho,s,t,\xi)-(-1)^{k+1}R(-\rho,s,t,\xi)=O(\rho^{k+2})$. Thus
\[ \qint{\S^{n-1}}{Y_k(\xi)R(\rho,s,t,\xi)}{\xi}=\frac12\qint{\S^{n-1}}{Y_k(\xi)\sibb{R(\rho,s,t,\xi)+(-1)^kR(-\rho,s,t,\xi)}}{\xi}=O(\rho^{k+2}). \]
This proves the claim and completes the proof of the lemma.
\end{proof}

It remains to compute the spherical integral in \eqref{eq-radial-energy-remainder}.

\begin{lem}\label{lem-spherical-moments}
For $Y_1$ and $Y_2$ defined above, we have
\[\begin{aligned}
   \qint{\S^{n-1}}{Y_1(\xi)^2}{\xi}
      &=\frac{\norm{\S^{n-1}}}{n}\norm{\grad h(o)}^2,\\
   \qint{\S^{n-1}}{Y_2(\xi)^2}{\xi}
      &=\frac{2\norm{\S^{n-1}}}{n(n+2)}\norm{\sibb{\Hess h-\frac13\Ric}^\circ}^2.
\end{aligned}\]
\end{lem}

\begin{proof}
Let $e_1,\ldots,e_n$ be an orthonormal basis of $T_oM$ and write $\xi_i=\inner{\xi}{e_i}$. Since $\xi$ is the outward unit normal to the unit ball $\mathbb B\subset T_oM$ at $\xi\in\S^{n-1}$, the divergence theorem gives
\[ \qint{\S^{n-1}}{\xi_i^2}{\xi}
   =\qint{\S^{n-1}}{\inner{\xi_i e_i}{\xi}}{\xi}
   =\qint{\mathbb B}{\pt_i x_i}{x}=\frac{\norm{\S^{n-1}}}{n}. \]
For $i\ne j$, we have $\qint{\S^{n-1}}{\xi_i\xi_j}{\xi}=0$ by symmetry. Thus
\[\begin{aligned}
   \qint{\S^{n-1}}{Y_1(\xi)^2}{\xi}&=\qint{\S^{n-1}}{\sibb{\sum_{i=1}^n\inner{\grad h(o)}{e_i}\xi_i}^2}{\xi}=\sum_{i=1}^n\inner{\grad h(o)}{e_i}^2\qint{\S^{n-1}}{\xi_i^2}{\xi}\\
   &=\frac{\norm{\S^{n-1}}}{n}\norm{\grad h(o)}^2.
\end{aligned}\]

For any $i\ne j$, taking the orthogonal transformation $\eta_i=(\xi_i+\xi_j)/\sqrt{2}$, $\eta_j=(\xi_i-\xi_j)/\sqrt{2}$ on the $(i,j)$-plane, we have
\[\begin{aligned}
   \qint{\S^{n-1}}{\xi_i^4}{\xi}=\qint{\S^{n-1}}{\eta_i^4}{\eta}=\frac14\qint{\S^{n-1}}{\sibb{\xi_i+\xi_j}^4}{\xi}=\frac14\qint{\S^{n-1}}{\sibb{\xi_i^4+6\xi_i^2\xi_j^2+\xi_j^4}}{\xi},
\end{aligned}\]
where the integral of the terms of odd degree in $\xi_i$ is zero by symmetry. Since $\xi_i^4$ and $\xi_j^4$ have the same integral, we obtain
\[\qint{\S^{n-1}}{\xi_i^4}{\xi}=3\qint{\S^{n-1}}{\xi_i^2\xi_j^2}{\xi}.\]
Fixing $i$ and using $\sum_{j\ne i}\xi_i^2\xi_j^2=\xi_i^2(1-\xi_i^2)$, we have
\[(n-1)\qint{\S^{n-1}}{\xi_{i}^{2}\xi_{j}^{2}}{\xi}=\qint{\S^{n-1}}{\xi_{i}^{2}}{\xi}-\qint{\S^{n-1}}{\xi_{i}^{4}}{\xi}.\]
Thus, we obtain
\[\qint{\S^{n-1}}{\xi_i^4}{\xi}=3\qint{\S^{n-1}}{\xi_i^2\xi_j^2}{\xi}=\frac{3\norm{\S^{n-1}}}{n(n+2)}.\]

Let $\lambda_1,\ldots,\lambda_n$ be the eigenvalues of $\sibb{\Hess h-\frac13\Ric}^\circ$. Let $e_1,\ldots,e_n$ be an orthonormal eigenbasis and let $\xi_{i}$ denote the coordinates of $\xi$ in this basis. Then $Y_2(\xi)=\sum_i\lambda_i\xi_i^2$. Since $\sum_i\lambda_i=0$, a direct computation gives
\[ Y_2(\xi)^2=\sum_i\lambda_i^2\xi_i^4+2\sum_{i<j}\lambda_i\lambda_j\xi_i^2\xi_j^2,\qquad 2\sum_{i<j}\lambda_i\lambda_j=\sibb{\sum_i\lambda_i}^2-\sum_i\lambda_i^2=-\sum_i\lambda_i^2. \]
It follows that
\[\qint{\S^{n-1}}{Y_2^2}{\xi}=\frac{\norm{\S^{n-1}}}{n(n+2)}\sibb{3\sum_i\lambda_i^2+2\sum_{i<j}\lambda_i\lambda_j}=\frac{2\norm{\S^{n-1}}}{n(n+2)}\sum_i\lambda_i^2=\frac{2\norm{\S^{n-1}}}{n(n+2)}\norm{\sibb{\Hess h-\frac13\Ric}^\circ}^2.\]
\end{proof}

Taking $p=2$ and $h=0$ in Theorem~\ref{prop-radial-error}, we obtain the following answer to Jauregui's question.

\begin{corr}\label{corr-jauregui}
Let $n\geq3$ and $\lambda>1$, and let $\psi_2$ be the solution of \eqref{eq-radial-ode} for $p=k=2$. Then
\[ \lim_{\rho\to0^+}
   \frac{\scrC_{A_0,2}(\rho,\lambda\rho)-\Cap_{2,0}(B_\rho,B_{\lambda\rho})}{\rho^{n+2}}
   =\frac{2\norm{\S^{n-1}}\iint{1}{\lambda}{t \psi_2(t)}{t}}
          {9n(n+2)\sibb{\iint{1}{\lambda}{t^{1-n}}{t}}^2}\norm{\Ric_o^\circ}^2. \]
In particular, the limit vanishes if and only if $\Ric_o^\circ=0$.
\end{corr}

\section{Capacity comparisons}\label{sec-upperBound}

In this section, we prove the upper and lower capacity bounds and characterize their equality cases. The bounds follow from comparisons for $\laplace_h r$. The radial identities below are used both for the Laplacian comparison and to recover $\Hess r=(w'/w)(g-\ud r\tensor\ud r)$ in the equality cases.

\begin{lem}\label{lem-upper-radial-identities}
Let $0\leq r_0<R_0\leq\infty$ and let $w\in C^2((r_0,R_0))$ be positive. For any $x\notin\cut{o}$ with $r_0<r(x)<R_0$, we have
\begin{equation}\label{eq-model-rigidity-defect-unweighted}
\begin{aligned}
    \frac{1}{w^2}\pt_r\sibb{w^2\sibb{\laplace r-(n-1)\frac{w'}{w}}}
    &=-\norm{\Hess r-\frac{w'}{w}(g-\ud r\tensor\ud r)}^2-\sibb{\Ric(\grad r,\grad r)+(n-1)\frac{w''}{w}}.
\end{aligned}
\end{equation}
Furthermore, let $f\in C^2((r_0,R_0))$ and write $\sigma=\norm{\S^{n-1}}w^{n-1}\ue^f$. For any $x\notin\cut{o}$ with $r_0<r(x)<R_0$, we have
\begin{equation}\label{eq-model-rigidity-defect-infty}
\begin{aligned}
    \frac{1}{w^2}\pt_r\sibb{w^2\sibb{\laplace_h r-\frac{\sigma'}{\sigma}}}
    &=-\norm{\Hess r-\frac{w'}{w}(g-\ud r\tensor\ud r)}^2+2\frac{w'}{w}(\pt_r h-f')\\
    &\quad-\sibb{\Ric_h^\infty(\grad r,\grad r)+(n-1)\frac{w''}{w}+f''}.
\end{aligned}
\end{equation}
For any $N>0$, in the same region, we have
\begin{equation}\label{eq-model-rigidity-defect}
\begin{aligned}
    \frac{1}{w^2}\pt_r\sibb{w^2\sibb{\laplace_h r-\frac{\sigma'}{\sigma}}}
    &=-\norm{\Hess r-\frac{w'}{w}(g-\ud r\tensor\ud r)}^2+(\pt_r h-f')\sibb{2\frac{w'}{w}-\frac{\pt_r h+f'}{N}}\\
    &\quad-\sibb{\Ric_h^N(\grad r,\grad r)+(n-1)\frac{w''}{w}+f''+\frac{(f')^2}{N}}.
\end{aligned}
\end{equation}
\end{lem}
\begin{proof}
Applying the weighted Bochner formula \eqref{eq-weighted-bochner} to $r$ and using $\norm{\grad r}=1$, we obtain
\[0=\frac{1}{2}\laplace_h\norm{\grad r}^2=\norm{\Hess r}^2+\pt_r(\laplace_h r)+\Ric_h^\infty(\grad r,\grad r).\]
For $N>0$, it follows that
\begin{equation}\label{eq-pt-laplaceh-r}
\begin{aligned}
    \pt_r(\laplace_h r)&=-\norm{\Hess r}^2-\Ric_h^\infty(\grad r,\grad r)\\
    &=-\norm{\Hess r}^2-\Ric_h^N(\grad r,\grad r)-\frac{(\pt_r h)^2}{N}.
\end{aligned}
\end{equation}
Direct differentiation gives
\begin{equation}\label{eq-key-gradent-temp1}
    \frac{1}{w^2}\pt_r\sibb{w^2\sibb{\laplace_h r-\frac{\sigma'}{\sigma}}}=\pt_r(\laplace_h r)-(n-1)\sibb{\frac{w''}{w}+\frac{(w')^2}{w^2}}-f''+2\frac{w'}{w}(\laplace_h r-f').
\end{equation}
Meanwhile, since $\Hess r(\grad r,\cdot)=0$, it holds that
\[\norm{\Hess r-\frac{w'}{w}\sibb{g-\ud r\tensor\ud r}}^{2}=\norm{\Hess r}^{2}-2\frac{w'}{w}\sibb{\laplace_{h}r-\pt_{r}h}+(n-1)\frac{(w')^{2}}{w^2}.\]
Together with \eqref{eq-key-gradent-temp1} and \eqref{eq-pt-laplaceh-r}, this gives \eqref{eq-model-rigidity-defect-infty}. Actually, a direct calculation shows that
\[2\frac{w'}{w}\sibb{\pt_{r}h-f'}-\frac{(\pt_{r}h)^2-(f')^2}{N}=(\pt_{r}h-f')\sibb{2\frac{w'}{w}-\frac{\pt_{r}h+f'}{N}}.\]
Combining this with \eqref{eq-model-rigidity-defect-infty}, we obtain \eqref{eq-model-rigidity-defect}.
Setting $f=h=0$ in \eqref{eq-model-rigidity-defect-infty} gives \eqref{eq-model-rigidity-defect-unweighted}.
\end{proof}

Since $\cut{o}$ has measure zero, the identities in Lemma~\ref{lem-upper-radial-identities} hold almost everywhere in $\{r_0<r<R_0\}$.

For the rigidity in Theorems~\ref{thm-mainUpper} and~\ref{thm-mainLower}, we reduce it to $\Hess r=w'/w (g-\ud r\tensor \ud r)$ by the following lemma.

\begin{lem}\label{lem-model-hessian-rigidity}
Let $R>0$ and let $w\in C^\infty([0,R))$ satisfy $w(0)=0$, $w'(0)=1$, and $w(t)>0$ for every $t\in(0,R)$. Suppose $B_R\intersect\cut{o}=\emptyset$ and
\begin{equation}\label{eq-model-hessian-rigidity}
    \Hess r=\frac{w'}{w}(g-\ud r\tensor\ud r)\qtext{in}\{0<r<R\}.
\end{equation}
Then $g_w$ extends smoothly across the origin and $g=g_w$ in $B_R$ in polar coordinates.
\end{lem}

\begin{proof}
Denote $g=\ud r^2+g_r$ in polar coordinates. By \eqref{eq-model-hessian-rigidity},
\[ \frac{1}{2}\scrL_{\pt_r} g_r=\Hess r|_{T\S^{n-1}}=\frac{w'}{w}g_r. \]
This implies that $\pt_r(w^{-2}g_r)=0$, and so $w^{-2}g_r$ is constant in $r$. Since $w(r)/r\to 1$ and $r^{-2}g_r\to g_{\S^{n-1}}$ as $r\to0^+$, it follows that $w^{-2}g_r=g_{\S^{n-1}}$ for any $0<r<R$. Thus $g_w=\exp_o^*g$ away from the origin. Since $g$ is smooth at $o$, $g_w$ extends smoothly across the origin.
\end{proof}

\subsection{Upper comparison}\label{ssec-upperComparison}

For any positive $C^1$ profile $\sigma$ satisfying $\laplace_h r\leq\sigma'/\sigma$ away from the cut locus, Theorem~\ref{thm-upper} bounds the weighted $p$-capacity in terms of the radial capacity associated with $\sigma$. For the model profile $\sigma=\norm{\S^{n-1}}w^{n-1}\ue^f$, each of \eqref{eq-main-upper-curvature}, \eqref{eq-main-infty-curvature} and \eqref{eq-main-finite-model-curvature} implies
\[ \laplace_h r\leq(n-1)\frac{w'}{w}+f'=\frac{\sigma'}{\sigma}\qtext{in}\{x:0<r(x)<R_0\}\minus\cut{o}. \]

Under \eqref{eq-main-upper-curvature}, the bound follows from Proposition~\ref{prop-classicComparison}(i) with $\theta=f'$. Under \eqref{eq-main-infty-curvature}, all terms on the right of \eqref{eq-model-rigidity-defect-infty} are nonpositive. Under \eqref{eq-main-finite-model-curvature}, the curvature bound and $\pt_r h\leq f'\leq Nw'/w$ also make the right-hand side of \eqref{eq-model-rigidity-defect} nonpositive. In both cases $w^2(\laplace_h r-\sigma'/\sigma)$ is non-increasing before its cut time for $r<R_0$. By the asymptotic behavior listed in \eqref{eq-center-laplacian} and \eqref{eq-center-warping}, the desired inequality $\laplace_h r\leq\sigma'/\sigma$ holds in $\set{0<r(x)<R_0}\minus\cut{o}$.

For $f''\geq0$ and $\Ric_h^\infty(\grad r,\grad r)\geq-(n-1)w''/w$, the comparison under \eqref{eq-main-infty-curvature} is also given in \cite{HPR20}.

\begin{thm}\label{thm-upper}
Let $0\leq r_0<R_0\leq\infty$ and let $\sigma\in C^1((r_0,R_0))$ be positive. Suppose that
\[ \laplace_h r\leq\frac{\sigma'(r)}{\sigma(r)}\qtext{in}\set{x:r_0<r(x)<R_0}\minus\cut{o}. \]
Then $A_h/\sigma$ is non-increasing for $t\in(r_0,R_0)$, and for every $p>1$ and $r_0<\rho<R<R_0$,
\begin{equation}\label{eq-cap-upper-laplacer}
    \frac{\Cap_{p,h}(B_\rho,B_R)}{A_h(\rho)}\leq\frac{\scrC_{\sigma,p}(\rho,R)}{\sigma(\rho)}. 
\end{equation}
\end{thm}

\begin{proof}
For each $\xi\in\S^{n-1}$, the identity \eqref{eq-polar-identity} gives
\[ \pt_t\log\frac{J_h(t,\xi)}{\sigma(t)}=\laplace_h r(\gamma_\xi(t))-\frac{\sigma'(t)}{\sigma(t)}\leq0\quad\forall t\in(r_0,\min\{c(\xi),R_0\}). \]
Since $\h{J}_h(t,\xi)=0$ for $t\geq\cut{\xi}$, it follows that $\h{J}_h/\sigma$ is non-increasing on $(r_0,R_0)$. Thus, for any $r_0<\rho<R<R_0$,
\[\frac{A_{h}(\rho)}{\sigma(\rho)}=\qint{\S^{n-1}}{\frac{\h{J}_h(\rho,\xi)}{\sigma(\rho)}}{\xi}\geq \qint{\S^{n-1}}{\frac{\h{J}_h(R,\xi)}{\sigma(R)}}{\xi}=\frac{A_{h}(R)}{\sigma(R)}.\]

Fix $p>1$. For $t\in[\rho,R]$, $\sigma$ is positive and continuous, and $A_h$ and $1/A_h$ are bounded. The monotonicity of $A_h(t)/\sigma(t)$ and \eqref{eq-procapLessCap} give
\begin{equation}\label{eq-upperEnergy}
\begin{aligned}
    \Cap_{p,h}(B_\rho,B_R)&\leq\scrC_{A_{h},p}(\rho,R)=\sibb{\iint{\rho}{R}{A_{h}(t)^{-\frac{1}{p-1}}}{t}}^{1-p} \leq\sibb{\iint{\rho}{R}{\sibb{\frac{A_{h}(\rho)}{\sigma(\rho)}\sigma(t)}^{-\frac{1}{p-1}}}{t}}^{1-p}\\
    &=\frac{A_{h}(\rho)}{\sigma(\rho)}\scrC_{\sigma,p}(\rho,R).
\end{aligned}
\end{equation}
Dividing by $A_h(\rho)$ proves the capacity estimate.
\end{proof}

Suppose $r_0=0$ and $\lim_{t\to0^+}\sigma(t)/t^{n-1}=\norm{\S^{n-1}}$. The monotonicity of $A_h/\sigma$ gives
\begin{equation}\label{eq-upper-area-normalized}
    \frac{A_h(t)}{\sigma(t)}\leq\lim_{s\to0^+}\frac{A_h(s)}{\sigma(s)}=\ue^{h(o)}\quad\forall t\in(0,R_0).
\end{equation}
Using \eqref{eq-upper-area-normalized} and Theorem~\ref{thm-upper} yields the following corollary.

\begin{corr}\label{corr-upper-center}
Under the assumptions of Theorem~\ref{thm-upper}, suppose that $r_0=0$ and $\lim_{t\to0^+}\sigma(t)/t^{n-1}=\norm{\S^{n-1}}$. Then, for each $p>1$ and any $0<\rho<R<R_0$,
\begin{equation}\label{eq-upper-normalized}
    \Cap_{p,h}(B_\rho,B_R)\leq\ue^{h(o)}\scrC_{\sigma,p}(\rho,R).
\end{equation}
\end{corr}

\begin{rem}\label{corr-upper-infinity}
Suppose $R_0=\infty$ in Theorem~\ref{thm-upper}. Letting $R\to\infty$ gives $\Cap_{p,h}(B_\rho,B_R)\searrow\Cap_{p,h}(B_\rho)$ and $\calI_{\sigma,p}(\rho,R)\nearrow\calI_{\sigma,p}(\rho,\infty)$. Hence, for $\rho>r_0$,
\begin{equation}\label{eq-cap-upper-infty}
    \frac{\Cap_{p,h}(B_\rho)}{A_h(\rho)}\leq\frac{\scrC_{\sigma,p}(\rho,\infty)}{\sigma(\rho)}.
\end{equation}
Taking the same limit in \eqref{eq-upper-normalized} gives $\Cap_{p,h}(B_\rho)\leq\ue^{h(o)}\scrC_{\sigma,p}(\rho,\infty)$ under the hypotheses of Corollary~\ref{corr-upper-center}.

If $\calI_{\sigma,p}(\rho,\infty)=\infty$ for some $\rho>r_0$, then the same holds for every $\rho>r_0$. Thus \eqref{eq-cap-upper-infty} gives $\Cap_{p,h}(B_\rho)=0$ for every $\rho>r_0$, and $M$ is weighted $p$-parabolic.
\end{rem}

The relations $\sigma=\norm{\S^{n-1}}w^{n-1}\ue^f$, $w(t)/t\to1$ and $f(0)=0$ give $\sigma(t)/t^{n-1}\to\norm{\S^{n-1}}$ as $t\to 0^{+}$, so Theorem~\ref{thm-upper} and Corollary~\ref{corr-upper-center} yield \eqref{eq-main-upper-capacity} with $r_0=0$.

We next consider the rigidity in Theorem~\ref{thm-mainUpper}. Under the assumptions of Theorem~\ref{thm-upper}, fix $r_0<\rho<R<R_0$. We claim that the equality in \eqref{eq-cap-upper-laplacer} for some $p>1$ implies that
\begin{equation}\label{eq-upper-equality}
    B_R\intersect\cut{o}=\emptyset,\qquad \laplace_h r=\frac{\sigma'(r)}{\sigma(r)}\qtext{in}B_R\minus\b{B_\rho}.
\end{equation}
Suppose equality in \eqref{eq-cap-upper-laplacer} holds for some $p>1$. By \eqref{eq-upperEnergy}, this implies
\[0=\calI_{A_h,p}(\rho,R)-\sibb{\frac{A_h(\rho)}{\sigma(\rho)}}^{-\frac{1}{p-1}}\calI_{\sigma,p}(\rho,R)=\iint{\rho}{R}{\mibb{A_h(t)^{-1/(p-1)}-\sibb{\frac{A_h(\rho)}{\sigma(\rho)}\sigma(t)}^{-1/(p-1)}}}{t}.\]
The integrand is nonnegative by the monotonicity of $A_h/\sigma$. Hence $A_h(t)/\sigma(t)=A_h(\rho)/\sigma(\rho)$ for almost every $t\in[\rho,R)$. By monotonicity, $A_h/\sigma$ is constant on $[\rho,R)$.

Suppose that $\cut{\xi_0}<R$ for some $\xi_0\in\S^{n-1}$. Since $M$ is complete and noncompact, there is a ray from $o$, so $\cut{\xi_1}=\infty$ for some $\xi_1\in\S^{n-1}$. By the continuity of the cut time, we can choose $\rho<s<t<R$ such that $\set{\xi\in\S^{n-1}:s<\cut{\xi}<t}$ is nonempty and open, and hence has positive measure.
In these directions, $\h{J}_h/\sigma$ drops from a positive value at $s$ to zero at $t$. Together with the monotonicity in every direction, this gives $A_h(s)/\sigma(s)>A_h(t)/\sigma(t)$, contradicting the constancy of $A_h/\sigma$ on $[\rho,R)$. Thus $B_R\intersect\cut{o}=\emptyset$.

For any $\rho<t<R$, we now have
\[ 0=\frac{A_h(\rho)}{\sigma(\rho)}-\frac{A_h(t)}{\sigma(t)}
=\qint{\S^{n-1}}{\sibb{\frac{J_h(\rho,\xi)}{\sigma(\rho)}-\frac{J_h(t,\xi)}{\sigma(t)}}}{\xi}. \]
Since the integrand is continuous and nonnegative, it vanishes for every $\xi\in\S^{n-1}$. Differentiating $J_h(t,\xi)/\sigma(t)=J_h(\rho,\xi)/\sigma(\rho)$ with respect to $t$ and using \eqref{eq-polar-identity}, we obtain $\laplace_h r=\sigma'/\sigma$ in $B_R\minus\b{B_\rho}$. This proves the claim. 

For equality in the first inequality of Theorem~\ref{thm-mainUpper}, we apply the claim with $r_0=0$.

Under \eqref{eq-main-upper-curvature}, it follows that
\[ 0=\laplace_h r-\frac{\sigma'}{\sigma}=\laplace r-(n-1)\frac{w'}{w} +\pt_r h-f'\quad\forall r\in(\rho,R). \]
The condition in \eqref{eq-main-upper-curvature} gives $\pt_r h-f'\leq 0$ and $\laplace r-(n-1)w'/w\leq 0$ in $B_R\minus\b{B_\rho}$. Hence $\pt_r h=f'$ and $\laplace r=(n-1)w'/w$ in $B_R\minus\b{B_\rho}$.
By \eqref{eq-model-rigidity-defect-unweighted}, $w^2(\laplace r-(n-1)w'/w)$ is non-increasing in $r$. Since its limit at $o$ is zero, for any $0<t\leq\rho<s<R$, we have
\[ 0\geq\mibb{w^2\sibb{\laplace r-(n-1)\frac{w'}{w}}}_{r=t}
   \geq\mibb{w^2\sibb{\laplace r-(n-1)\frac{w'}{w}}}_{r=s}=0. \]
Thus, for any $0<r<R$, the identity \eqref{eq-model-rigidity-defect-unweighted} gives
\[0=\frac{1}{w^2}\pt_r\mibb{w^2\sibb{\laplace r-(n-1)\frac{w'}{w}}} \leq-\norm{\Hess r-\frac{w'}{w}(g-\ud r\tensor\ud r)}^2\leq 0.\]
This implies that $\Hess r=w'/w (g-\ud r\tensor\ud r)$ for any $r\in(0,R)$, so Lemma~\ref{lem-model-hessian-rigidity} gives $g=g_w$ in $B_R$.

Under \eqref{eq-main-infty-curvature}, the same argument as under \eqref{eq-main-upper-curvature} implies that $\laplace_h r=\sigma'/\sigma$ holds for any $0<r<R$. The curvature condition, together with $w'(\pt_r h-f')\leq 0$ and the identity \eqref{eq-model-rigidity-defect-infty}, gives
\[ 0=\frac{1}{w^2}\pt_r\mibb{w^2\sibb{\laplace_h r-\frac{\sigma'}{\sigma}}} \leq-\norm{\Hess r-\frac{w'}{w}(g-\ud r\tensor\ud r)}^2\leq0. \]
The above inequality forces $\Hess r=(w'/w)(g-\ud r\tensor\ud r)$ for any $0<r<R$, and so Lemma~\ref{lem-model-hessian-rigidity} gives $g=g_w$ in $B_R$. Using $\laplace_h r=\sigma'/\sigma$ and $\laplace r=\tr_{g}\Hess r=(n-1)w'/w$ for $0<r<R$, we get $\pt_r h=\laplace_{h}r-\laplace r=f'$. Integrating from $o$ gives $h(r)=h(o)+f(r)$ in $B_R$.

Under \eqref{eq-main-finite-model-curvature}, the inequality $\pt_r h\leq f'\leq Nw'/w$ gives
\[ \pt_r h-f'\leq0,\qquad 2\frac{w'}{w}-\frac{\pt_r h+f'}{N}\geq\frac{f'-\pt_r h}{N}\geq0. \]
Thus, together with the curvature condition and \eqref{eq-model-rigidity-defect}, the same argument gives $g=g_w$ and $h=h(o)+f(r)$ in $B_R$.

For the rigidity result of the second inequality in \eqref{eq-main-upper-capacity}, we combine \eqref{eq-cap-upper-laplacer} with \eqref{eq-upper-area-normalized} to obtain
\[ \Cap_{p,h}(B_\rho,B_R)\leq \frac{A_h(\rho)}{\sigma(\rho)}\scrC_{\sigma,p}(\rho,R) \leq\ue^{h(o)}\scrC_{\sigma,p}(\rho,R), \]
where $\sigma=\norm{\S^{n-1}}w^{n-1}\ue^f$ and $f(0)=0$. If $\Cap_{p,h}(B_\rho,B_R)=\ue^{h(o)}\scrC_{\sigma,p}(\rho,R)$, then we have
\[ \Cap_{p,h}(B_\rho,B_R)=\frac{A_h(\rho)}{\sigma(\rho)}\scrC_{\sigma,p}(\rho,R). \]
The above argument gives $g=g_w$ in $B_R$ and $A_h/\sigma\equiv \ue^{h(o)}$ in $[\rho,R)$. Since $\ue^{h(o)}$ is the limit of $A_h/\sigma$ at $o$, the monotonicity of $A_h/\sigma$ gives $A_h/\sigma\equiv\ue^{h(o)}$ in $(0,R)$. By the same argument as above, we obtain $h=h(o)+f(r)$ in $B_R$.

Conversely, suppose that $g=g_w$ in $B_R$ and $\pt_r h=f'$ in $B_R\minus\b{B_\rho}$. Then
\[ \frac{J_h(t,\xi)}{J_h(\rho,\xi)}=\frac{\sigma(t)}{\sigma(\rho)}=\frac{A_h(t)}{A_h(\rho)}\quad\forall t\in(\rho,R),\ \xi\in\S^{n-1}. \]
Thus $J_h/A_h(t)$ is constant for any $t\in (\rho,R)$. Meanwhile, by \eqref{eq-radial-residual}, we know that $\laplace_{h,p}\varphi=0$ in $B_R\minus\b{B_\rho}$ about the radial potential $\varphi$ with respect to $A_h$.
As in Subsection~\ref{ssec-weighCapac}, it suffices to consider $u\in W_0^{1,p}(B_R,\ud\mu_h)$ with $u\equiv1$ in $B_\rho$. If $R<\inj(o)$, then $u$ and $\varphi$ have the same traces, namely $1$ on $\pt B_\rho$ and $0$ on $\pt B_R$. For $R=\inj(o)$, the same holds on the annulus by taking a $C_0^\infty(B_R)$ approximating sequence for $u$ under the isometry.

Since $\laplace_{h,p}\varphi=0$ in $B_R\minus\b{B_\rho}$, we have
\[ \qint{B_R\minus\b{B_\rho}}{\norm{\grad u}^p}{\mu_h}
\geq\qint{B_R\minus\b{B_\rho}}{\norm{\grad\varphi}^p}{\mu_h}
=\scrC_{A_h,p}(\rho,R). \]
Taking the infimum over $u$ and using \eqref{eq-procapLessCap}, we obtain
\[ \Cap_{p,h}(B_\rho,B_R)=\scrC_{A_h,p}(\rho,R)=\frac{A_h(\rho)}{\sigma(\rho)}\scrC_{\sigma,p}(\rho,R). \]
If $\pt_r h=f'$ in $B_R\minus\{o\}$, then $A_h(\rho)/\sigma(\rho)=\ue^{h(o)}$, so equality also holds in the second inequality. This completes the proof of Theorem~\ref{thm-mainUpper}.

\begin{rem}\label{rem-asymptotic-capacity}
In Theorem~\ref{thm-mainUpper}, suppose $R_0=\infty$ and $\calI_{\sigma,p}(\rho,\infty)=\infty$ for some $p>1$ and $\rho>0$. For any fixed $t>\rho$, the monotonicity of capacity and Theorem~\ref{thm-upper} give
\[\begin{aligned}
\limsup_{R\to\infty}\frac{\Cap_{p,h}(B_\rho,B_R)}{\ue^{h(o)}\scrC_{\sigma,p}(\rho,R)}
&\leq\frac{A_h(t)}{\ue^{h(o)}\sigma(t)}\lim_{R\to\infty}\frac{\scrC_{\sigma,p}(t,R)}{\scrC_{\sigma,p}(\rho,R)}
=\frac{A_h(t)}{\ue^{h(o)}\sigma(t)}\lim_{R\to\infty}\sibb{1-\frac{\calI_{\sigma,p}(\rho,t)}{\calI_{\sigma,p}(\rho,R)}}^{1-p}\\
&=\frac{A_h(t)}{\ue^{h(o)}\sigma(t)}\leq1.
\end{aligned}\]
If the upper limit is $1$, then $A_h/\sigma\equiv\ue^{h(o)}$ on $(0,\infty)$ by monotonicity and \eqref{eq-upper-area-normalized}. Thus, by the same argument as in the proof of Theorem~\ref{thm-mainUpper}, the upper limit is $1$ if and only if $(M,g,o)$ is isometric to $(M_w^n,g_w,o)$ and $h=h(o)+f(r)$ in $M$.
\end{rem}

Recall the Laplacian comparison in \cite[Theorem~3.1]{HPR20}. Let $w$ satisfy \eqref{eq-warpedAssumption} and let $N>0$. If
\begin{equation*}\tag{C4}\label{eq-finiteN-curvature}
    \Ric_h^N(\grad r,\grad r)\geq-(n+N-1)\frac{w''(r)}{w(r)}\qtext{in}\{0<r<R_0\}\minus\cut{o},
\end{equation*}
then
\[ \laplace_h r\leq(n+N-1)\frac{w'(r)}{w(r)}=\frac{\sigma_N'(r)}{\sigma_N(r)}\qtext{in}\{0<r<R_0\}\minus\cut{o}, \]
where $\sigma_N=\norm{\S^{n-1}}w^{n+N-1}$.

For $p>1$ and $0<\rho<R<R_0$, Theorem~\ref{thm-upper} with $\sigma=\sigma_N$ gives
\[ \frac{\Cap_{p,h}(B_\rho,B_R)}{A_h(\rho)}
   \leq\frac{\scrC_{\sigma_N,p}(\rho,R)}{\sigma_N(\rho)}. \]
The asymptotics of $\laplace_h r$ and $w'/w$ at $o$ yield the following strict inequality.

\begin{corr}\label{corr-finiteN}
Suppose that \eqref{eq-finiteN-curvature} holds. Then $A_h(t)/w(t)^{n+N-1}$ is strictly decreasing for $t\in(0,R_0)$ and, for $p>1$ and $0<\rho<R<R_0$,
\[ \frac{\Cap_{p,h}(B_\rho,B_R)}{A_h(\rho)} <\frac{1}{w(\rho)^{n+N-1}}\sibb{\iint{\rho}{R}{w(t)^{-\frac{n+N-1}{p-1}}}{t}}^{1-p}. \]
\end{corr}

\begin{proof}
Comparing the curvature term in \eqref{eq-model-rigidity-defect} with \eqref{eq-finiteN-curvature}, we take $f(r)=N\log w(r)$ for $0<r<R_0$. Then $\sigma=\sigma_N$ and
\[\begin{aligned}
    (n-1)\frac{w''}{w}+f''+\frac{(f')^2}{N}
    &=(n+N-1)\frac{w''}{w},\\
    (\pt_r h-f')\sibb{2\frac{w'}{w}-\frac{\pt_r h+f'}{N}}
    &=-\frac{1}{N}\sibb{\pt_r h-N\frac{w'}{w}}^2.
\end{aligned}\]
In $\set{0<r<R_0}\minus\cut{o}$, substituting these identities into \eqref{eq-model-rigidity-defect} and using \eqref{eq-finiteN-curvature} gives
\[ \pt_r\mibb{w^2\sibb{\laplace_h r-(n+N-1)\frac{w'}{w}}}
   \leq-\frac{w^2}{N}\sibb{\pt_r h-N\frac{w'}{w}}^2\leq0. \]
Meanwhile, the asymptotics of \eqref{eq-center-laplacian} and \eqref{eq-center-warping} give
\[ \lim_{r\to0^+}r\sibb{\laplace_h r-(n+N-1)\frac{w'(r)}{w(r)}}
   =(n-1)-(n+N-1)=-N<0. \]
Thus $w^2(\laplace_h r-(n+N-1)w'/w)$ is negative near $o$ and remains negative by radial monotonicity. By \eqref{eq-polar-identity}, it follows that
\[ \pt_r\log\frac{J_h(r,\xi)}{w(r)^{n+N-1}}
   =\laplace_h r-(n+N-1)\frac{w'(r)}{w(r)}<0
   \quad\forall r\in(0,\min\set{c(\xi),R_0}). \]

Using $\h{J}_h(t,\xi)=0$ for $t\geq\cut{\xi}$, we obtain for any $0<\rho<R<R_0$
\[ \frac{A_h(\rho)}{w(\rho)^{n+N-1}}-\frac{A_h(R)}{w(R)^{n+N-1}}
   =\qint{\S^{n-1}}{\sibb{\frac{\h{J}_h(\rho,\xi)}{w(\rho)^{n+N-1}}
   -\frac{\h{J}_h(R,\xi)}{w(R)^{n+N-1}}}}{\xi}>0. \]
Since the integrand is nonnegative on $\S^{n-1}$ and strictly positive in $\{\xi:c(\xi)>R\}$, and the corresponding set has positive measure, we know that $A_h/\sigma_N$ is strictly decreasing. Hence
\[ \frac{\Cap_{p,h}(B_\rho,B_R)}{A_h(\rho)} <\frac{\scrC_{\sigma_N,p}(\rho,R)}{\sigma_N(\rho)}=\frac{1}{w(\rho)^{n+N-1}}\sibb{\iint{\rho}{R}{w(t)^{-\frac{n+N-1}{p-1}}}{t}}^{1-p}. \]
This completes the proof of Corollary~\ref{corr-finiteN}.
\end{proof}

\subsection{Lower comparison}\label{ssec-lowercompa-profi}

Under the conditions of Theorem~\ref{thm-mainLower}, if $\sigma=\norm{\S^{n-1}}w^{n-1}\ue^f$, then Proposition~\ref{prop-classicComparison} gives
\[ \laplace_h r=\laplace r+\pt_r h\geq(n-1)\frac{w'}{w}+f'
   =\frac{\sigma'}{\sigma}\qtext{in}\set{0<r<R_0}. \]
Thus, as in Subsection~\ref{ssec-upperComparison}, we first establish the following theorem for a general positive function $\sigma$.

\begin{thm}\label{thm-lower}
Let $0\leq r_0<R_0\leq\inj(o)$ and let $\sigma\in C^1((r_0,R_0))$ with $\sigma>0$. Suppose that
\[ \laplace_h r\geq\frac{\sigma'(r)}{\sigma(r)}\qtext{in}\set{x:r_0<r(x)<R_0}. \]
Then $A_h/\sigma$ is non-decreasing on $(r_0,R_0)$, and for each $p>1$ and any $r_0<\rho<R<R_0$, we have
\begin{equation}\label{eq-lower-capacity-ratio}
    \frac{\Cap_{p,h}(B_\rho,B_R)}{A_h(\rho)}\geq\frac{\scrC_{\sigma,p}(\rho,R)}{\sigma(\rho)}.
\end{equation}
\end{thm}

\begin{proof}
For each $\xi\in\S^{n-1}$, since $R_0\leq\inj(o)\leq c(\xi)$, the identity \eqref{eq-polar-identity} gives
\[ \pt_r\log\frac{J_h(r,\xi)}{\sigma(r)}
   =\laplace_h r-\frac{\sigma'(r)}{\sigma(r)}\geq0\quad\forall r\in(r_0,R_0). \]
Thus, for any $r_0<\rho<R<R_0$,
\[ \frac{A_h(\rho)}{\sigma(\rho)}
   =\qint{\S^{n-1}}{\frac{J_h(\rho,\xi)}{\sigma(\rho)}}{\xi}
   \leq\qint{\S^{n-1}}{\frac{J_h(R,\xi)}{\sigma(R)}}{\xi}
   =\frac{A_h(R)}{\sigma(R)}. \]

Fix $p>1$ and let $v\in\calT(B_\rho,B_R)$. For almost every $\xi\in\S^{n-1}$, we have $v(\cdot,\xi)\in W^{1,p}(\rho,R)$ with $v(\rho,\xi)=1$ and $v(R,\xi)=0$ by Fubini's theorem and the trace theorem. By \eqref{eq-profile-lower}, we obtain, for almost every $\xi\in\S^{n-1}$,
\[ \iint{\rho}{R}{|\pt_t v(t,\xi)|^pJ_h(t,\xi)}{t}
   \geq\scrC_{J_h(\cdot,\xi),p}(\rho,R)=\sibb{\iint{\rho}{R}{J_h(t,\xi)^{-\frac1{p-1}}}{t}}^{1-p}. \]
Since $|\pt_t v|\leq\norm{\grad v}$, integrating over $\S^{n-1}$ gives
\[\qint{B_R\minus\b{B_\rho}}{\norm{\grad v}^p}{\mu_h}
   \geq\qint{\S^{n-1}}{\iint{\rho}{R}{|\pt_t v(t,\xi)|^pJ_h(t,\xi)}{t}}{\xi}\geq\qint{\S^{n-1}}{\sibb{\iint{\rho}{R}{J_h(t,\xi)^{-\frac1{p-1}}}{t}}^{1-p}}{\xi}.\]
Hence, taking the infimum over $v\in\calT(B_\rho,B_R)$, we have
\begin{equation}\label{eq-lowerEnergy}
   \Cap_{p,h}(B_\rho,B_R)
   \geq\qint{\S^{n-1}}{\sibb{\iint{\rho}{R}{J_h(t,\xi)^{-\frac1{p-1}}}{t}}^{1-p}}{\xi}.
\end{equation}
For $p=2$ and $h=0$, the above inequality was obtained by Grigor'yan \cite{G99a} on manifolds with a pole.
Meanwhile, since $J_h(t,\xi)/\sigma(t)\geq J_h(\rho,\xi)/\sigma(\rho)$ for any $\rho\leq t\leq R$, we have
\[\sibb{\iint{\rho}{R}{J_h(t,\xi)^{-\frac1{p-1}}}{t}}^{1-p}\geq\sibb{\iint{\rho}{R}{\sibb{\frac{J_h(\rho,\xi)}{\sigma(\rho)}\sigma(t)}^{-\frac1{p-1}}}{t}}^{1-p}=\frac{J_h(\rho,\xi)}{\sigma(\rho)}\scrC_{\sigma,p}(\rho,R).\]
Substituting this inequality into \eqref{eq-lowerEnergy}, we obtain
\[ \frac{\Cap_{p,h}(B_\rho,B_R)}{A_h(\rho)}
   \geq\frac{1}{A_h(\rho)}\qint{\S^{n-1}}{\frac{J_h(\rho,\xi)}{\sigma(\rho)}\scrC_{\sigma,p}(\rho,R)}{\xi}
   =\frac{\scrC_{\sigma,p}(\rho,R)}{\sigma(\rho)}. \]
This is the desired inequality \eqref{eq-lower-capacity-ratio} and the proof is complete.
\end{proof}

Suppose $r_0=0$ and $\lim_{t\to0^+}\sigma(t)/t^{n-1}=\norm{\S^{n-1}}$. The monotonicity of $A_h/\sigma$ gives
\begin{equation}\label{eq-lower-area-normalized}
    \frac{A_h(t)}{\sigma(t)}\geq\lim_{s\to0^+}\frac{A_h(s)}{\sigma(s)}=\ue^{h(o)}\quad\forall t\in(0,R_0).
\end{equation}
Combining \eqref{eq-lower-area-normalized} with Theorem~\ref{thm-lower} yields the following corollary.

\begin{corr}\label{corr-lower-center}
Under the assumptions of Theorem~\ref{thm-lower}, suppose that $r_0=0$ and $\lim_{t\to0^+}\sigma(t)/t^{n-1}=\norm{\S^{n-1}}$. Then, for each $p>1$ and any $0<\rho<R<R_0$,
\begin{equation}\label{eq-lower-normalized}
    \Cap_{p,h}(B_\rho,B_R)\geq\ue^{h(o)}\scrC_{\sigma,p}(\rho,R).
\end{equation}
\end{corr}

\begin{rem}\label{rem-lower-infinity}
Suppose $R_0=\infty$ in Theorem~\ref{thm-lower}. Then $\inj(o)=\infty$, i.e., $o$ is a pole. 
Under the assumptions of Corollary~\ref{corr-lower-center}, letting $R\to\infty$ in \eqref{eq-lower-normalized} gives
\[ \Cap_{p,h}(B_\rho)\geq\ue^{h(o)}\scrC_{\sigma,p}(\rho,\infty)\quad\forall\rho>0. \]
If $\calI_{\sigma,p}(\rho,\infty)<\infty$ for some $\rho>r_0$, then $\scrC_{\sigma,p}(\rho,\infty)>0$. Hence $\Cap_{p,h}(B_\rho)>0$ and $M$ is weighted $p$-hyperbolic.
\end{rem}

For $\sigma=\norm{\S^{n-1}}w^{n-1}\ue^f$, since $w'(0)=1$ and $f(0)=0$, we have
\[ \lim_{t\to0^+}\frac{\sigma(t)}{t^{n-1}}
   =\norm{\S^{n-1}}\lim_{t\to0^+}\sibb{\frac{w(t)}{t}}^{n-1}\ue^{f(t)}
   =\norm{\S^{n-1}}. \]
Thus Theorem~\ref{thm-lower} and Corollary~\ref{corr-lower-center} yield \eqref{eq-main-lower-capacity} with $r_0=0$.

We next consider the rigidity in Theorem~\ref{thm-mainLower}. Under the conditions of Theorem~\ref{thm-lower}, fix $r_0<\rho<R<R_0$. We claim that equality in \eqref{eq-lower-capacity-ratio} for some $p>1$ implies that
\begin{equation}\label{eq-lower-equality}
   \laplace_h r=\frac{\sigma'(r)}{\sigma(r)}\qtext{in}B_R\minus\b{B_\rho}.
\end{equation}
Indeed, if equality holds in \eqref{eq-lower-capacity-ratio}, then the right-hand side of \eqref{eq-lowerEnergy} equals $A_h(\rho)\scrC_{\sigma,p}(\rho,R)/\sigma(\rho)$. Thus
\[ 0=\qint{\S^{n-1}}{\sibb{
    \sibb{\iint{\rho}{R}{J_h(t,\xi)^{-\frac1{p-1}}}{t}}^{1-p}
    -\frac{J_h(\rho,\xi)}{\sigma(\rho)}\scrC_{\sigma,p}(\rho,R)}}{\xi}. \]
The integrand is continuous and nonnegative by the monotonicity of $J_h/\sigma$. Hence it vanishes for every $\xi\in\S^{n-1}$, and so
\[ 0=\iint{\rho}{R}{\sibb{
    \sibb{\frac{J_h(\rho,\xi)}{\sigma(\rho)}\sigma(t)}^{-\frac1{p-1}}
    -J_h(t,\xi)^{-\frac1{p-1}}}}{t}. \]
Since the integrand is continuous and nonnegative, it follows that $J_h(t,\xi)/\sigma(t)=J_h(\rho,\xi)/\sigma(\rho)$ for any $t\in[\rho,R]$. By \eqref{eq-polar-identity}, this proves the claim.

If equality holds in the first inequality of \eqref{eq-main-lower-capacity}, we apply \eqref{eq-lower-equality} with $\sigma=\norm{\S^{n-1}}w^{n-1}\ue^f$. Then
\[ 0=\laplace_h r-\frac{\sigma'}{\sigma}
   =\laplace r-(n-1)\frac{w'}{w}+\pt_r h-f'\qtext{in}B_R\minus\b{B_\rho}. \]
By Proposition~\ref{prop-classicComparison} and $\pt_r h\geq f'$, it follows that
\[ \laplace r=(n-1)\frac{w'}{w},\qquad \pt_r h=f'\qtext{in}B_R\minus\b{B_\rho}. \]
Integrating $\pt_r h=f'$ gives $h(t,\xi)=h(\rho,\xi)+f(t)-f(\rho)$ for any $\rho<t<R$ and any $\xi\in\S^{n-1}$ by the continuity of $h$.

Now we extend the first equality to $0<r<R$. By Proposition~\ref{prop-classicComparison}, we know that $\Hess r-(w'/w)(g-\ud r\tensor\ud r)$ is nonnegative definite, so it follows that
\begin{equation}\label{eq-lower-rigidity-hess-temp1}
   \norm{\Hess r-\frac{w'}{w}(g-\ud r\tensor\ud r)}^2\leq\sibb{\laplace r-(n-1)\frac{w'}{w}}^2.
\end{equation}
Substituting $\Ric(\grad r,\grad r)\leq-(n-1)w''/w$ into \eqref{eq-model-rigidity-defect-unweighted}, we obtain
\begin{equation}\label{eq-lower-rigidity-temp1}
   \pt_r\sibb{w^2\sibb{\laplace r-(n-1)\frac{w'}{w}}}\geq-w^2\sibb{\laplace r-(n-1)\frac{w'}{w}}^2.
\end{equation}
Meanwhile, we know that  
\[\pt_r\log\sibb{\frac{J}{w^{n-1}}}=\laplace r-(n-1)\frac{w'}{w}.\]
Thus, multiplying the ordinary differential inequality \eqref{eq-lower-rigidity-temp1} by $J/w^{n-1}$ gives
\[ \pt_r\sibb{\frac{J}{w^{n-1}}w^2\sibb{\laplace r-(n-1)\frac{w'}{w}}}\geq0. \]
Thus, for any $0<t\leq\rho<s<R$, we have
\[ 0\leq\sibb{\frac{J}{w^{n-1}}w^2\sibb{\laplace r-(n-1)\frac{w'}{w}}}_{r=t}\leq\sibb{\frac{J}{w^{n-1}}w^2\sibb{\laplace r-(n-1)\frac{w'}{w}}}_{r=s}=0. \]
Hence $\laplace r=(n-1)w'/w$ for any $0<r<R$ since $R\leq \inj(o)$ implies that $J(r,\xi)>0$ for all $\xi\in\S^{n-1}$. Together with \eqref{eq-lower-rigidity-hess-temp1}, this implies that $\Hess r=(w'/w)(g-\ud r\tensor\ud r)$ in $\{0<r<R\}$, and Lemma~\ref{lem-model-hessian-rigidity} gives $g=g_w$ in $B_R$.

For the rigidity of the second inequality of Theorem~\ref{thm-mainLower}, we combine \eqref{eq-lower-capacity-ratio} with \eqref{eq-lower-area-normalized} to obtain
\[ \Cap_{p,h}(B_\rho,B_R)\geq\frac{A_h(\rho)}{\sigma(\rho)}\scrC_{\sigma,p}(\rho,R) \geq\ue^{h(o)}\scrC_{\sigma,p}(\rho,R). \]
If $\Cap_{p,h}(B_\rho,B_R)=\ue^{h(o)}\scrC_{\sigma,p}(\rho,R)$, then
\[ \Cap_{p,h}(B_\rho,B_R)=\frac{A_h(\rho)}{\sigma(\rho)}\scrC_{\sigma,p}(\rho,R),\qquad \frac{A_h(\rho)}{\sigma(\rho)}=\ue^{h(o)}. \]
By the above argument, these two equalities give the desired rigidity.

Conversely, if $g=g_w$ in $B_R$ and $\pt_r h=f'$ in $B_R\minus\b{B_\rho}$, then $A_h(t)/\sigma(t)=A_h(\rho)/\sigma(\rho)$ for any $\rho\leq t<R$. By \eqref{eq-procapLessCap} and the definition of $\scrC_{A_h,p}(\rho,R)$,
\[ \Cap_{p,h}(B_\rho,B_R)\leq\scrC_{A_h,p}(\rho,R)
   =\frac{A_h(\rho)}{\sigma(\rho)}\scrC_{\sigma,p}(\rho,R). \]
Hence equality holds in the first inequality for each $p>1$. If $h=h(o)+f(r)$ in $B_R$, then $A_h(\rho)=\ue^{h(o)}\sigma(\rho)$, so equality also holds in the second inequality for each $p>1$. This completes the proof of Theorem~\ref{thm-mainLower}.


\subsection{A Liouville-type theorem}\label{ssec-supersolution-growth}

Capacity estimates are closely related to Liouville-type problems. Under the assumptions of Remark~\ref{corr-upper-infinity}, $\calI_{\sigma,p}(\rho,\infty)=\infty$ implies that $M$ is weighted $p$-parabolic. If a weak $p$-supersolution $u$ in $M$ is bounded from below, the Liouville property in Subsection~\ref{ssec-weighCapac} shows that $u$ is constant almost everywhere.

This argument no longer applies without this assumption of a lower bound on $u$. We first verify that $\calI_{\sigma,p}(\rho,r)$ is a weak supersolution, and then construct a subsolution with boundary values $m(\rho)$ and $m(R)$ by scaling $\calI_{\sigma,p}(\rho,r)$, where
\[m(t):=\inf_{B_t}u=\min_{\b{B_t}}u.\]
And then, the weak comparison principle yields the following theorem.

\begin{thm}\label{thm-supersolution-growth}
Let $p>1$, $\rho>0$ and let $\sigma\in C^1([\rho,\infty))$ be a positive function. Suppose that $\calI_{\sigma,p}(\rho,\infty)=\infty$ and
\[ \laplace_h r\leq\frac{\sigma'}{\sigma}\qtext{in}M\minus(\b{B_\rho}\cup\cut{o}). \]
Then every continuous weak supersolution $u$ of $-\laplace_{h,p}u\geq0$ in $M$ satisfying
\begin{equation}\label{eq-liouville-condition-m}
   \liminf_{R\to\infty}\frac{m(R)}{-\calI_{\sigma,p}(\rho,R)}=0
\end{equation}
is constant in $M$.
\end{thm}

\begin{proof}
As in the proof of Theorem~\ref{thm-upper}, we have
\[ \pt_t\log\frac{J_h(t,\xi)}{\sigma(t)}
   =\laplace_h r(t,\xi)-\frac{\sigma'(t)}{\sigma(t)}\leq0
   \quad\forall t\in(\rho,c(\xi)). \]
Since $\pt_t\calI_{\sigma,p}(\rho,t)=\sigma(t)^{-1/(p-1)}$, for any nonnegative $\phi\in C_0^\infty(M\minus\b{B_\rho})$ we obtain
\[\begin{aligned}
   \qint{M\minus\b{B_\rho}}{\norm{\grad\calI_{\sigma,p}(\rho,r)}^{p-2}
     \inner{\grad\calI_{\sigma,p}(\rho,r)}{\grad\phi}}{\mu_h}&=\int_{\{c(\xi)>\rho\}}\int_\rho^{c(\xi)}\frac{J_h(t,\xi)}{\sigma(t)}\pt_t\phi(t,\xi)\ud t\ud\xi\\
   &\geq-\int_{\{c(\xi)>\rho\}}\int_\rho^{c(\xi)}
       \pt_t\sibb{\frac{J_h(t,\xi)}{\sigma(t)}}\phi(t,\xi)\ud t\ud\xi\geq0.
\end{aligned}\]
Here the inequality follows from integration by parts, since $\phi(\rho,\xi)=0$ and $\lim_{t\to c(\xi)^-}\frac{J_h(t,\xi)}{\sigma(t)}\phi(t,\xi)\geq0$ regardless of whether $c(\xi)$ is finite or infinite. Thus $\calI_{\sigma,p}(\rho,r)$ is a weak supersolution in $M\minus\b{B_\rho}$.

For any $R>\rho$, let
\[ v=m(\rho)-\frac{m(\rho)-m(R)}{\calI_{\sigma,p}(\rho,R)}\calI_{\sigma,p}(\rho,r). \]
Since $m(\rho)\geq m(R)$, $v$ is a weak subsolution in $B_R\minus\b{B_\rho}$ and
\[ v=m(\rho)\leq u\qtext{on}\pt B_\rho,\qquad v=m(R)\leq u\qtext{on}\pt B_R. \]
By the weak comparison principle, $v\leq u$ in $B_R\minus\b{B_\rho}$. Since $v$ is non-increasing in $r$ and $u\geq m(\rho)$ in $B_\rho$, we have
\[ m(t)\geq v(t)=m(\rho)-\frac{m(\rho)-m(R)}{\calI_{\sigma,p}(\rho,R)}\calI_{\sigma,p}(\rho,t)
   \quad\forall t\in(\rho,R). \]
Hence we have
\begin{equation}\label{eq-supersolution-growth}
   \frac{m(\rho)-m(t)}{\calI_{\sigma,p}(\rho,t)}
   \leq\frac{m(\rho)-m(R)}{\calI_{\sigma,p}(\rho,R)}.
\end{equation}
For $p=2$, $h=0$ and $\Ric\geq0$, see also Jian and Zhang \cite{JZ25} for the corresponding three-circle inequality.

Fix $t>\rho$. Together with $\calI_{\sigma,p}(\rho,\infty)=\infty$ and \eqref{eq-liouville-condition-m}, it gives
\[ 0\leq\frac{m(\rho)-m(t)}{\calI_{\sigma,p}(\rho,t)}
   \leq\liminf_{R\to\infty}\frac{m(\rho)-m(R)}{\calI_{\sigma,p}(\rho,R)}
   =\liminf_{R\to\infty}\frac{m(R)}{-\calI_{\sigma,p}(\rho,R)}=0. \]
Thus $m(t)=m(\rho)$ for any $t>\rho$ and hence $u$ attains its global minimum in $\b{B_{\rho}}$.
Therefore, the strong minimum principle \cite[Theorem~3.3]{MV13} gives $u\equiv m(\rho)$ in $M$.
\end{proof}

\begin{rem}
Condition~\eqref{eq-liouville-condition-m} is sharp. Indeed, on a smooth weighted $p$-parabolic model with $\sigma=A_f^w$, for any $a>0$ the function $u=-a\calI_{\sigma,p}(\rho,r)$, extended by zero to $\b{B_\rho^w}$, is a nonconstant weak supersolution with
\[ \frac{m(R)}{-\calI_{\sigma,p}(\rho,R)}=a\quad\forall R>\rho. \]
\end{rem}

Rimoldi \cite[Remark~11]{Rim14} observed that if $\Ric_h^\infty\geq D(1+r)^{-\mu}g$ in $M$ for some $D>0$ and $0\leq\mu\leq1$, then every function $u$ bounded from below and satisfying $-\laplace_h u\geq0$ in $M$ is constant.
Theorem~\ref{thm-supersolution-growth} allows us to extend this result to each $p>1$ under the weaker assumption.

\begin{prop}\label{prop-liouville-radial-curvature}
Let $p>1$. Suppose that for some $D>0$ and $0\leq\mu\leq1$,
\[ \Ric_h^\infty(\grad r,\grad r)\geq\frac{D}{(1+r)^\mu}
   \qtext{in}M\minus(\cut{o}\cup\{o\}). \]
Then every continuous weak supersolution $u$ of $-\laplace_{h,p}u\geq0$ in $M$ satisfying
\[ u(x)\geq-C\ue^{b r(x)}\quad\forall x\in M \]
for some $C,b>0$ is constant in $M$.
\end{prop}

\begin{proof}
Fix $0<a<\inj(o)$. Integrating \eqref{eq-radial-riccati-infty} as in the proof of \cite[Proposition~4.3]{PRRS11}, we obtain
\[ \laplace_h r\leq\max_{\pt B_a}\laplace_h r-D\iint{a}{r}{(1+t)^{-\mu}}{t}
   \qtext{in}M\minus(\b{B_a}\cup\cut{o}). \]
Take $c>b$ and let $\sigma(t)=\ue^{-(p-1)ct}$. Since $\mu\leq1$, the integral diverges as $r\to\infty$. Hence for some $\rho>a$,
\[ \laplace_h r\leq-(p-1)c=\frac{\sigma'}{\sigma}
   \qtext{in}M\minus(\b{B_\rho}\cup\cut{o}). \]
Since
\[ \calI_{\sigma,p}(\rho,R)=\iint{\rho}{R}{\ue^{ct}}{t}=\frac{\ue^{cR}-\ue^{c\rho}}{c},\qquad -C\ue^{bR}\leq m(R)\leq u(o), \]
condition~\eqref{eq-liouville-condition-m} holds. The conclusion follows from Theorem~\ref{thm-supersolution-growth}.
\end{proof}

\section*{Acknowledgements}
The authors used GPT 6 Astra (OpenAI) to help develop their ideas for the proof of Theorem~\ref{prop-radial-error}. The authors take
responsibility for all mathematical arguments and conclusions. The authors are deeply grateful to Changwei Xiong for his helpful comments and suggestions.

\end{document}